%% file: main.tex
\documentclass[preprint]{elsarticle}

\usepackage{amsfonts,amsmath,amssymb,amsthm,mathrsfs,mathtools,upgreek}

\newtheorem{corr}{Corollary}

\newtheorem{rem}{Remark}

\newtheorem{prop}{Proposition}
\newtheorem{defn}{Definition}
\newtheorem{problem}{Problem}

\newtheorem{ex}{Example}

\usepackage{hyperref}

\usepackage{algorithm}
\usepackage{algorithmic}

\usepackage{multicol}

\usepackage{tikz}
\usetikzlibrary{arrows.meta}
\usepackage{listofitems} % for \readlist to create arrays
\tikzstyle{mynode}=[thick,draw=blue,fill=blue!20,circle,minimum size=0.5]
\usepackage{standalone}
\usepackage{soul}

\journal{Nonlinear Analysis: Hybrid Systems}

\begin{document}

\begin{frontmatter}

\title{SAVER-Tubes: SAmpling-Based VERification of Black-Box Systems With Stochastic Reach Tubes\tnoteref{t1}}
\tnotetext[t1]{Approved for public release; distribution is unlimited. Public Affairs approval \#AFRL-2026-1576. 
The views and conclusions contained herein are those of the authors and should not be interpreted as necessarily representing the official policies or endorsements, either expressed or implied, of Air Force Research Laboratory, US Space Force, Dept. of Air Force, and/or the U.S. Government.}

\author[1,6]{Vignesh Sivaramakrishnan\corref{cor1}}
\ead{vignesh.sivaramakrishnan.3cc.ext@afresearchlab.com}
\author[2]{Rosalyn Devonport}
\ead{devonport@unm.edu}
\author[3]{Joshua Y. Pilipovsky}
\ead{joshua.y.pilipovsky@rtx.com}
\author[4]{Krishna C. Kalagarla}
\ead{krizchai@amazon.com}
\author[5]{Panagiotis Tsiotras}
\ead{tsiotras@gatech.edu}
\author[2]{Meeko M.K. Oishi}
\ead{oishi@unm.edu}
\author[6]{Sean A. Phillips}
\ead{sean.phillips.9@spaceforce.mil}

\cortext[cor1]{Corresponding author}

\affiliation[1]{organization={National Academies of Sciences, National Research Council (NRC)},
addressline={Kirtland AFB},
city={New Mexico},
postcode={87117},
country={U.S.A.}}
\affiliation[2]{organization={University of New Mexico},
addressline={Albuquerque},
city={New Mexico},
postcode={87106},
country={U.S.A.}}
\affiliation[3]{organization={RTX Technology Research Center (RTRC)},
addressline={East Hartford},
city={Connecticut},
postcode={06108},
country={U.S.A.}}
\affiliation[4]{organization={Amazon},
addressline={Seattle},
city={Washington},
postcode={98109},
country={U.S.A.}}
\affiliation[5]{organization={Georgia Institute of Technology},
addressline={Atlanta},
city={Georgia},
postcode={30332},
country={U.S.A.}}
\affiliation[6]{organization={Air Force Research Laboratory},
addressline={Kirtland AFB},
city={New Mexico},
postcode={87117},
country={U.S.A.}}

%% Abstract
\begin{abstract}
%% Text of abstract

We present a sampling-based approach  to compute stochastic reachable tubes from trajectory data, with computation that scales linearly with the time horizon for a fixed number of sampled trajectories.
The proposed approach exploits sublevel set representations of stochastic reachable sets and tubes, selecting the smallest sublevel sets consistent with the sampled data.   
We exploit scenario optimization and root finding via the Dvoretzky–Kiefer–Wolfowitz inequality and establish the sample requirements for trajectory-level guarantees prior to simulation. 
We compare these two approaches on multiple examples, including closed-loop dynamical systems with neural network controllers under both full-state and vision-based state estimation, and certify and tighten reach tubes produced from stochastic mixed-monotonicity and conformal prediction methods.
\end{abstract}

%% Keywords
\end{frontmatter}
% \linenumbers

\begin{figure}
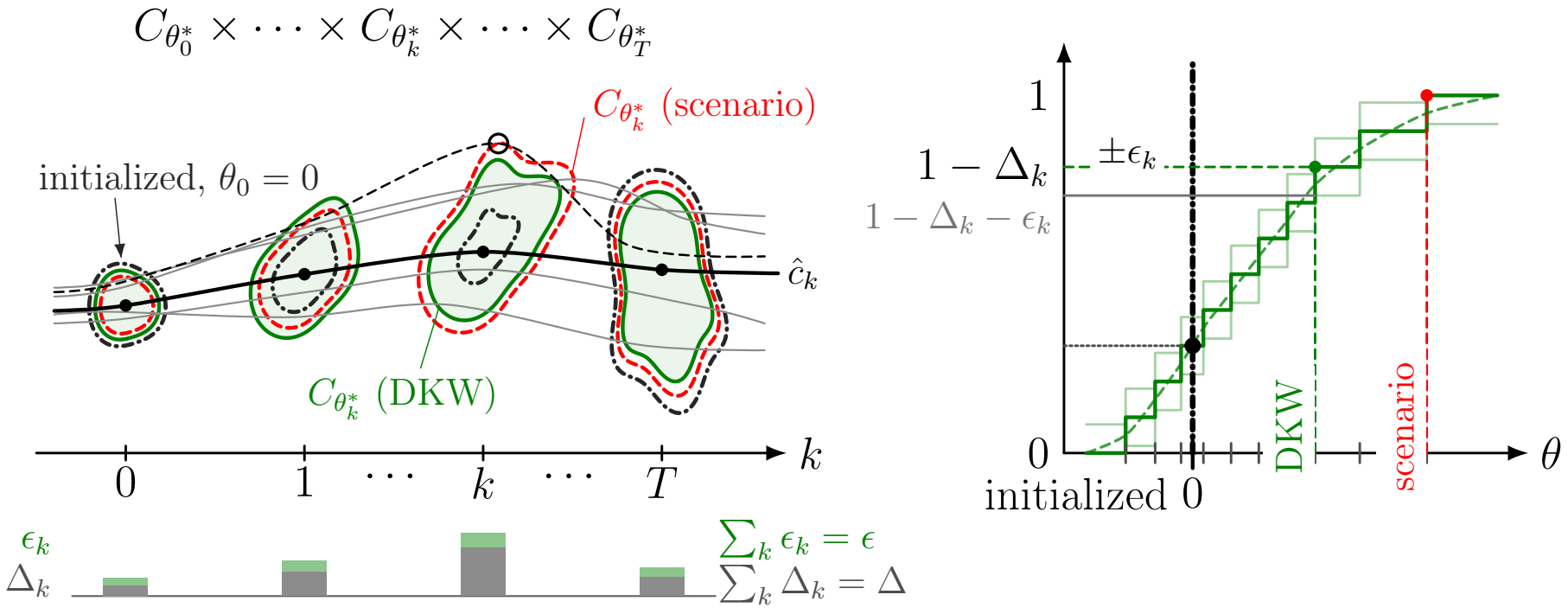

    \centering
    \includestandalone[width=\linewidth]{figures/overview}
    \vspace{-24pt}
\caption{SAVER-Tubes. (a) Time-varying sublevel sets, initialized at level zero (black dash-dot), are enlarged or shrunk at each time step to form a reach tube with a trajectory-level guarantee, with the time-varying allocations in the bars below. (b) Level selection at time step $k$ from the empirical CDF, where the scenario approach (red) takes the smallest level that contains every trajectory sample and the DKW approach (green) takes the $(1-\Delta_k)$-quantile, certified by a band of width $\epsilon_k$ that holds over the entire CDF.}
    \label{fig:overview}
\end{figure}

\section{Introduction}\label{sec:intro}
As autonomous systems become increasingly complex, black-box, and end-to-end, determining whether they meet safety requirements against uncertain disturbances and modeling errors is becoming increasingly challenging~\cite{lang2021formal}.
Stochastic reachability analysis serves a major role in such safety analysis by characterizing the conditions under which the state of a system remains within a safe region of the state space with high probability \cite{abate2008probabilistic}.
Safety requirements are typically posed over an entire trajectory rather than at a single time, so the object of interest is a stochastic reach tube, a collection of sets, one per time step, that contains the entire trajectory with a prescribed probability.
However, stochastic reachability analysis can pose significant computational challenges, since in essence it requires analyzing all possible behaviors of the stochastic system. 
Model-based methods for forward stochastic reachability analysis require propagating distributional information through a dynamical model, and typically rely upon structural assumptions such as linearity of the dynamics and log-concavity of the probability distribution function \cite{vinod2017forward}, monotonicity~\cite{10886465}, or computationally efficient abstractions \cite{kariotoglou2017}.

Data-driven approaches to stochastic reachability take a variety of forms, including barrier certificates \cite{zamani24}, separating kernels \cite{thorpe2021learning}, and Gaussian mixture models \cite{hwang2024}.
Sampling-based methods, also known as \emph{data-driven reachability} methods, estimate reachable sets from a finite set of trajectory data without directly using dynamical model information.
While they also apply to non-stochastic systems~\cite{lew2021sampling,johannson23}, most data-driven reachability is stochastic, if only because of the randomized sampling scheme~\cite{pmlr-v120-devonport20a}.
These methods directly answer the challenge of reachability analysis for black- and grey-box dynamical models.
The difficulty, instead, is to provide a guarantee that the reachable set or tube approximated from the data is accurate.

Approaches that presume nothing about the system beyond access to state data resemble minimum-volume level set estimation of probability measures~\cite{scott2005learning}.
When restricted to a set class, they yield minimum-volume sets guaranteed, via statistical bounds, to contain the system's state at a given time.
These guarantees can either be \textit{a priori}, providing the number of samples required to achieve a desired level of probabilistic assurance before simulating the system, as with scenario optimization~\cite{pmlr-v120-devonport20a,lin2024verification} and conformal prediction~\cite{lindeman23,hashemi2024shift}, or \textit{a posteriori}, providing tighter sets and sharper guarantees through repeated simulation~\cite{dietrich2025data,dietrich2024nonconvex}.

{\em The main contribution of this paper is the construction of a sampling-based procedure that certifies a stochastic reach tube for a black-box system from time-varying sublevel set functions, which are either user-supplied or constructed from samples, with trajectory-level accuracy and confidence, with {\em a priori} sample requirements.} 
We build upon our previous work, a toolbox, SAVER, for sampling-based stochastic forward reachability analysis for neural network verification with \emph{a priori} guarantees \cite{sivaramakrishnan2025saver}.  
The main idea of SAVER is to represent stochastic reachable sets as sublevel sets of a signed distance function, in which the sublevel value indicates the desired likelihood of constraint satisfaction.
Given a user-provided guess for the stochastic reachable set, a desired accuracy, and desired confidence, SAVER modifies the set by finding the sublevel set of the signed distance function which minimally encompasses observed samples, via either scenario optimization or the Dvoretzky–Kiefer–Wolfowitz inequality.  
Here, we build upon the SAVER framework, to address data-driven stochastic reachability with a time-varying target tube.
The key innovation that we present here is the construction and implementation of a time-varying accuracy allocation for the DKW approach, which reduces conservatism as compared to an approach that insists on the same accuracy probability for all time-steps, yet is still amenable to trajectory-level guarantees.   

Specifically, because the DKW bands hold over all levels at once, a single batch of trajectories certifies every feasible choice of levels with time-varying violation allocations, whereas the scenario based method certifies its tube only at the accuracy its trajectory samples were drawn for.
We additionally construct two initialization schemes for the centers of the sublevel set functions, from sample statistics of independent set initialization trajectories or by propagating the mean through a model.
We also characterize the conservatism of Boole's inequality in the DKW approach and certify reach tubes from stochastic mixed-monotonicity and conformal prediction.

\section{Preliminaries and Problem Formulation}\label{sec:prelim}

\subsection{Mathematical preliminaries}

Let $(\Omega,\mathcal{M}(\Omega),P)$ be a probability space, with the set of outcomes $\Omega$, the $\sigma$-algebra of events $\mathcal{M}(\Omega)$, and the probability measure $P:\mathcal{M}(\Omega)\rightarrow [0,1]$.
For a random variable $\mathbf{y}: \Omega \rightarrow \mathcal{Y}$, the probability that $\mathbf{y}$ takes values in $S\in\mathcal{M}(\mathcal{Y})$ is $P(\mathbf{y}^{-1}(S))=P\left(\left\{ \omega\in\Omega : \mathbf{y}(\omega)\in S\right\}\right)$, a realization is denoted $y^{(i)}\sim P_{\mathbf{y}}$, and $\mathbf{1}_S(y)$ is the indicator function of a measurable set $S\subseteq\mathcal Y$.
We denote $1-\Delta$ as the probability of set accuracy, $1-\beta$ as the probability of set confidence, and $\epsilon$ as the error.

We consider a dynamical system described by the stochastic, nonlinear difference equation

\begin{equation}\label{eq:system}
    \mathbf{x}_{k+1} = f_k(\mathbf{x}_k,\mathbf{w}_k),
\end{equation}
with state $\mathbf{x}_k: \Omega \to \mathcal{X}\subseteq\mathbb{R}^n$ and disturbance $\mathbf{w}_k: \Omega \rightarrow \mathcal{W}_k\subseteq\mathbb{R}^p$
for time steps $k= 0,\hdots,T-1$ over some finite time horizon $T\in\mathbb{N}$.
We presume that, in general, we may not have access to an analytic description of the dynamics in (\ref{eq:system}), but that we do have access to observations of this process.

For dynamics of the form of (\ref{eq:system}), we define the {\em stochastic reachable set} and the {\em stochastic reachable tube}. 
\begin{defn}
    Let $\mathbf{x}_0,\mathbf{x}_1,\dotsc : \Omega\to\mathcal{X}$ be defined according to~\eqref{eq:system}.
    For $\Delta\in[0,1]$, a \emph{stochastic forward reachable set} of accuracy $1-\Delta$ for time step $k$ is a set $\mathcal{R}_k\subseteq\mathcal{X}$ that attains a probability mass $1-\Delta$ of the probability measure associated with the random variable $\mathbf{x}_k$. Formally, $\mathcal{R}_k$ is defined by possessing the property
\begin{equation}
    \label{eq:reach_set_condition}
    \mathbb{P}(\omega\in\Omega: \mathbf{x}_k(\omega)\in \mathcal{R}_k) \ge 1 - \Delta.
\end{equation}
\end{defn}
We extend this concept over a time horizon.

\begin{defn}
    Let $\mathbf{x}_0,\mathbf{x}_1,\dotsc : \Omega\to\mathcal{X}$ be defined according to~\eqref{eq:system}.
    For $\Delta\in[0,1]$, a \emph{stochastic forward reachable tube} of accuracy $1-\Delta$ over the time horizon $k_0,\dotsc,k_f$ is a set $\mathcal{R}_{k_0,\dotsc,k_f}\subseteq\mathcal{X}^{k_f-k_0+1}$ that attains a probability mass $1-\Delta$ of the probability measure associated with the joint random variable $(\mathbf{x}_{k_0},\dotsc,\mathbf{x}_{k_f})$. Formally, $\mathcal{R}_{k_0,\dotsc,k_f}$ is defined by possessing the property
\begin{equation}
    \label{eq:reach_tube_condition}
    \mathbb{P}(\omega\in\Omega: (\mathbf{x}_{k_0}(\omega),\dotsc,\mathbf{x}_{k_f}(\omega))\in \mathcal{R}_{k_0,\dotsc,k_f}) \ge 1 - \Delta.
\end{equation}
\end{defn}

For $\Delta=0$, a Cartesian product of reachable sets over the horizon $k_0,\dotsc,k_f$ is a reachable tube over the same horizon.
For $\Delta>0$, the product need not retain the accuracy of the individual sets, since a trajectory may lie outside a set at any of the time steps, and the following consequence of Boole's inequality takes its place.

\begin{prop}\label{prop:set_to_tube}
    Let $\mathcal{R}_{k_0},\dotsc,\mathcal{R}_{k_f}$ denote stochastic forward reachable sets for the system~\eqref{eq:system} \, where $\mathcal{R}_k\subseteq \mathcal{X}$ has accuracy $1-\Delta_k$ at time $k$. Then, the Cartesian product
    \begin{equation}
        \label{eq:reach_set_cartesian_tube}
        \mathcal{R}_{k_0}\times\dotso\times\mathcal{R}_{k_f}\subseteq \mathcal{X}^{k_f-k_0+1},
    \end{equation}
    is a stochastic forward reachable tube of accuracy $\max\{0,1-\sum_{k=k_0}^{k_f}\Delta_k\}$ for the system~\eqref{eq:system} over the time horizon $k_0,\dotsc,k_f$.
In particular,
\begin{equation}\label{eq:reach_set_union_inequality}
  \mathbb P\bigl(\omega\in\Omega:(\mathbf{x}_{k_0}(\omega),\ldots,\mathbf{x}_{k_f}(\omega))
    \in\mathcal R_{k_0}\times\cdots\times\mathcal R_{k_f}\bigr)
  \ge \max\Bigl\{0,\,1-\sum_{k=k_0}^{k_f}\Delta_k\Bigr\}.
\end{equation}
\end{prop}
\begin{proof}
By Boole's inequality,
\begin{equation}\label{eq:reach_tube_boole_proof}
  \mathbb{P}\left(\bigcup_{k=k_0}^{k_f}
    \{\omega\in\Omega:\mathbf{x}_k(\omega)\notin\mathcal R_k\}\right)\leq \sum_{k=k_0}^{k_f}\mathbb{P}\left(\omega\in\Omega:\mathbf{x}_k(\omega)\notin\mathcal R_k\right)\leq \sum_{k=k_0}^{k_f}\Delta_k.
\end{equation}
Taking complements and using non-negativity of probability establishes the
stated accuracy.
\end{proof}

\begin{rem}\label{rem:reach_tube_coverage}
    With $\Delta=\sum_{k=k_0}^{k_f}\Delta_k$, the bound~\eqref{eq:reach_set_union_inequality} holds with equality precisely when each set has accuracy exactly $1-\Delta_k$ and the events of lying outside the sets at distinct times are pairwise disjoint.
    Independence of the states does not make it an equality (Section~\ref{sec:conservatism}).
\end{rem}

\subsection{Problem formulation}

\begin{figure}
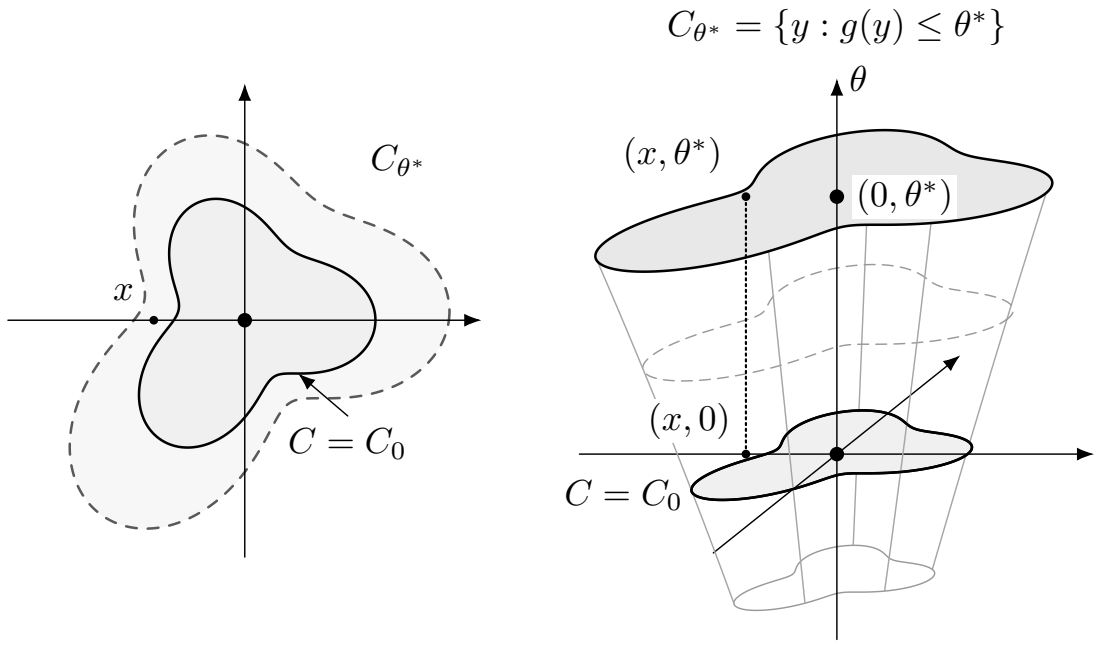

    \centering
    \includestandalone[width=0.6\linewidth]{figures/TikzNonConvex}
    \vspace{-12pt}
    \caption{Sublevel sets represent stochastic reachable sets through the level $\theta$.
    The left panel shows the nested nonconvex sets $C=C_0\subseteq C_{\theta^*}$ for $\theta^*>0$, with $x\in C_{\theta^*}\setminus C_0$.
    The right panel shows the same family of sets at different levels $\theta$.}
    \label{fig:cartoon}
\end{figure}

The goal of this paper is to compute stochastic reachable sets and tubes by exploiting sublevel set representations, with the aim of minimizing their volume subject to a desired accuracy $1-\Delta$.
As in Figure~\ref{fig:cartoon}, increasing the ``level'' of a sublevel set enlarges the set and decreasing it shrinks the set, so adjusting the level minimally over-approximates the stochastic reachable sets and tubes.

Consider a set $C\in\mathcal{M}(\mathcal{X})$ and a measurable function $g:\mathcal{X}\to\mathbb{R}$ such that $\{x\in\mathcal{X} : g(x)\le 0\} = C$, that is, $g$ is non-positive on $C$ and positive outside it.
We call $g$ a \emph{sublevel set function} that represents $C$.
One example is the signed distance function of any nonempty $C\subsetneq\mathcal X$ that is closed in $\mathcal X$.

The sublevel set function generates a one-parameter family of sets $C_\theta:\mathbb{R}\to\mathcal{M}(\mathcal{X})$ of the form 
\begin{equation}
  C_\theta = \{x\in\mathcal{X}: g(x) \le \theta\}. \label{eq:sublevelset} 
\end{equation}
We call $\theta$ the sublevel set value, or the level for short, since it sets which member of the family~\eqref{eq:sublevelset} is selected.
Different choices of $g$ yield different set geometries, including intervals, norm balls, ellipsoids, and more general polynomial sublevel sets, such as those constructed from inverse Christoffel functions~\cite{christoffel}.
The indicator functions succinctly capture set inclusion, with $\mathbf{1}_{C_\theta}(y)$ denoted as $\mathbf{1}_{\{g(y) \leq \theta\}}$.
\begin{rem}
    Note that $C_\theta \subseteq C$ for $\theta < 0$, and $C\subseteq C_\theta$ for $\theta > 0$, meaning that $C_\theta$ is an \emph{enlargement} of $C$ for positive $\theta$, and an \emph{ensmallment} of $C$ for negative $\theta$.  Also note that by construction, $C_0 = C$. 
\end{rem}

Modifying a sublevel set is accomplished by manipulating its level $\theta$, which makes the computation efficient.
The functions are fixed beforehand, leaving one level to optimize for a set and $T+1$ levels for a tube over $k=0,\ldots,T$.
Separate levels allow the time slices to be adjusted individually, whereas a shared level ties these adjustments together.
For sets, the smallest feasible level gives a minimum-volume set because the sublevel sets of the chosen function are nested.
For tubes, minimizing the sum of levels minimizes volume when all levels can simultaneously attain their individual feasible minima.
We therefore seek \emph{to minimize the volume of the stochastic reachable set or tube obtained from the chosen sublevel set functions, subject to a desired accuracy $1-\Delta$}, leading to the following synthesis problems.

\begin{problem}[Synthesis of stochastic reachable sets]
    \label{prob:sublevel_reachable_set}
    Given a system as in \eqref{eq:system}, a time-step $k\in\mathbb{N}$, a sublevel set function, $g_k$, and probability of satisfaction $1-\Delta$, solve
\begin{subequations}\label{opt:reach_set}
    \begin{align}
        \underset{\theta_k\in\mathbb{R}}{\textrm{min}.} &\quad \theta_k,\\
        \textrm{s.t.} &\quad \mathbb{P}(\omega\in\Omega: g_k(\mathbf{x}_k(\omega)) - \theta_k \leq 0) \geq 1-\Delta.\label{eq:reach_set_prob}
    \end{align}
\end{subequations} 
\end{problem}

\begin{problem}[Synthesis of stochastic reachable tubes]
    \label{prob:sublevel_reachable_tube}
    Given a system as in \eqref{eq:system}, a time-horizon $T\in\mathbb{N}$, a sequence of sublevel set functions, $\{g_k\}_{k=0}^{T}$, and probability of satisfaction $1-\Delta$, solve
    \begin{subequations}\label{opt:reach_tube}
    \begin{align}
        \underset{\theta\in\mathbb{R}^{T+1}}{\text{min}.} &\quad \sum_{k=0}^T\theta_k,\\
        \text{s.t.} &\quad \mathbb{P}\left(\bigcap_{k=0}^T\left\{\omega\in\Omega: g_k(\mathbf{x}_k(\omega)) - \theta_k \leq 0\right\}\right) \geq 1-\Delta.\label{eq:reach_tube_prob}
    \end{align}
\end{subequations}
\end{problem}

A feasible solution of Problem~\ref{prob:sublevel_reachable_tube} yields a stochastic forward reachable tube of accuracy $1-\Delta$, since~\eqref{eq:reach_tube_prob} is~\eqref{eq:reach_tube_condition} for the Cartesian product of the sublevel sets $\{x\in\mathcal{X}:g_k(x)\le\theta_k\}$, $k=0,\ldots,T$, and likewise a feasible solution of Problem~\ref{prob:sublevel_reachable_set} yields a stochastic forward reachable set.
Since these probability constraints require the trajectory distribution, which we do not presume to know, we enforce them from trajectory samples.

\section{Sampling-based approaches to sublevel set representations of stochastic reachable sets}
~\label{sec:approach}

To solve Problem~\ref{prob:sublevel_reachable_tube}, which requires knowledge of the trajectory distribution, we use $N$ independent and identically distributed trajectory samples $\{x_k^{(i)}\}_{k=0}^{T}$, $i=1,\ldots,N$, each generated by drawing $x_0^{(i)}\sim P_{\mathbf{x}_0}$ and $w_k^{(i)}\sim P_{\mathbf{w}_k}$ and evaluating~\eqref{eq:system}, or by running a simulator.
We satisfy the probability constraint at the desired accuracy $1-\Delta$ with confidence at least $1-\beta$ over the sampled trajectories, and characterize the number of trajectory samples each approach requires.
The resulting levels need not be optimal, but carry guarantees at the prescribed confidence when the sample requirements are met.

\subsection{Scenario Optimization}\label{sec:scenario}

Scenario optimization computes feasible solutions of chance-constrained programs by enforcing the constraint on sampled realizations~\cite{tempo2013randomized}.
For Problem~\ref{prob:sublevel_reachable_tube}, the scenario program is
\begin{subequations}\label{opt:levelSetScenarioTube}
    \begin{align}
        \underset{\theta\in\mathbb{R}^{T+1}}{\mathrm{min}.} &\quad \sum_{k=0}^{T} \theta_k,\\
        \mathrm{s.t.} &\quad g_k (x^{(i)}_k)-\theta_k\leq 0,\quad i\in\{1,\hdots,N\},\ k\in\{0,\hdots,T\}.
\end{align}
\end{subequations}
An optimal solution of a convex scenario program with $n_\theta$ decision variables satisfies the chance constraint with probability at least $1-\Delta$, with confidence at least $1-\beta$ with respect to the sampling distribution, when
\begin{equation}\label{eq:scenarioSamples}
    N \geq \left\lceil\frac{1}{\Delta} \left( \frac{\mathrm{e}}{\mathrm{e} - 1} \right) \left( \log \frac{1}{\beta} + n_{\theta} \right)\right\rceil
\end{equation}
\cite{tempo2013randomized,pmlr-v120-devonport20a}, with $n_\theta=T+1$ for a reach tube and $n_\theta=1$ for a reach set.
Program~\eqref{opt:levelSetScenarioTube} is a linear program whose constraints decouple across time, so it admits an explicit solution, as detailed in Algorithm~\ref{alg:scenarioReach}.
The levels $\theta_k^*=\max_{i=1,\ldots,N}g_k(x_k^{(i)})$ are the smallest whose sublevel sets contain all $N$ trajectory samples for the fixed sublevel set functions, which need not have convex zero sublevel sets.

\begin{algorithm}[t]
\caption{Reach Tubes via Scenario Optimization}
\label{alg:scenarioReach}
\begin{algorithmic}[1]
\REQUIRE Confidence, $\beta$; Probability of violation, $\Delta$; Sublevel set functions, $\{g_k\}_{k=0}^T$; Time horizon, $T$.
\ENSURE Set modification, $\theta^* = [\theta^*_0\cdots\theta^*_T]^{\mathsf{T}}$
\STATE Determine the number of trajectory samples, $N$, via \eqref{eq:scenarioSamples} with $n_{\theta}=T+1$ decision variables.
\STATE Draw $N$ independent trajectory samples, $\{x^{(i)}_k\}_{k=0}^{T}$, $i=1,\ldots,N$.
\FOR{$k\in\{0,\hdots,T\}$}
\STATE Set $\theta_k^*=\max_{i=1,\ldots,N}g_k(x_k^{(i)})$.
\ENDFOR
\RETURN $\theta^* = [\theta^*_0\cdots\theta^*_T]^{\mathsf{T}}$
\end{algorithmic}
\end{algorithm}

\subsection{Root-Finding via Dvoretzky–Kiefer–Wolfowitz Inequality}\label{sec:dkw}

For a fixed sublevel set function $g_k$, the cumulative distribution function (CDF) of $g_k(\mathbf{x}_k)$ and its empirical estimate from $N$ trajectory samples are
\begin{subequations}
\begin{align}
    \Phi_{g_k(\mathbf{x}_{k})}(\theta) &= \mathbb{E}[\mathbf{1}_{\{g_k(\mathbf{x}_{k}) \leq \theta\}}],\label{eq:CDF_set}\\
    \hat\Phi_{g_k(\mathbf{x}_k)}(\theta) &= \frac{1}{N}\sum_{i=1}^N\mathbf{1}_{\{g_k(x_k^{(i)})\leq \theta\}}.\label{eq:empirical_CDF_set}
\end{align}
\end{subequations}
The Dvoretzky–Kiefer–Wolfowitz (DKW) inequality bounds the worst-case error between~\eqref{eq:CDF_set} and~\eqref{eq:empirical_CDF_set},
\begin{equation}\label{eq:DKW}
P\Bigl(\sup_{\theta} |\hat\Phi_{g_k(\mathbf{x}_k)}(\theta) - \Phi_{g_k(\mathbf{x}_k)}(\theta)| > \epsilon\Bigr) \leq 2 \mathrm{exp}(-2N\epsilon^2)\leq \beta,
\end{equation}
for any error $\epsilon > 0$~\cite[Corollary 2]{massart1990tight}, where the rightmost inequality holds when
\begin{equation}
\label{eq:sampleBoundDKW}
N \geq \left\lceil -\frac{1}{2\epsilon^2}\ln\left(\frac{\beta}{2}\right) \right\rceil.
\end{equation}
The level is the empirical $(1-\Delta)$-quantile, found by root finding on the empirical CDF~\eqref{eq:empirical_CDF_set},
\begin{equation}\label{eq:root_finding}
    \theta^*=\inf\{\theta\in\mathbb{R}:\hat{\Phi}_{g_k(\mathbf{x}_k)}(\theta)\geq 1-\Delta\},
\end{equation}
and~\eqref{eq:DKW} ensures that $\Phi_{g_k(\mathbf{x}_k)}(\theta^*)\geq1-\Delta-\epsilon$ with confidence at least $1-\beta$, so that $\theta^*$ yields a reach set of accuracy $1-\Delta-\epsilon$~\cite{sivaramakrishnan2025saver}.

For reach tubes, the constraint~\eqref{eq:reach_tube_prob} involves the multivariate CDF
\begin{equation}\label{eq:CDF_tube}
    \Phi_{g_0(\mathbf{x}_{0}),\hdots,g_{k}(\mathbf{x}_{k}),\hdots,g_{T}(\mathbf{x}_{T})}(\theta_0,\hdots,\theta_T)= \mathbb{E}[\mathbf{1}_{\{g_{0}(\mathbf{x}_{0}) \leq \theta_0\}}\cdots\cdot\mathbf{1}_{\{g_{T}(\mathbf{x}_{T}) \leq \theta_T\}}],
\end{equation}
on which root finding over the $T+1$ levels is impractical, since the indicator functions are non-differentiable and multivariate bisection scales exponentially with the number of levels.
We therefore bound~\eqref{eq:CDF_tube} from below using~\eqref{eq:CDF_set}.

\begin{prop}\label{prop:boole_mult_CDF}
The multivariate CDF~\eqref{eq:CDF_tube}, which encodes \eqref{eq:reach_tube_prob}, satisfies the inequality 
    \begin{equation}\label{eq:booles_multivar_CDF}
        \Phi_{g_0(\mathbf{x}_{0}),\hdots,g_k(\mathbf{x}_{k}),\hdots,g_T(\mathbf{x}_{T})}(\theta_0,\hdots,\theta_T) \geq 1- \sum_{k=0}^{T}(1-\Phi_{g_k(\mathbf{x}_{k})}(\theta_k)).
    \end{equation}
\end{prop} 

\begin{proof}
The left-hand side of~\eqref{eq:booles_multivar_CDF} is the probability that the trajectory lies in the Cartesian product of the sets $\{x\in\mathcal{X}:g_k(x)\le\theta_k\}$, each of which has accuracy $\Phi_{g_k(\mathbf{x}_k)}(\theta_k)$ at time step $k$, so~\eqref{eq:booles_multivar_CDF} follows from Proposition~\ref{prop:set_to_tube} with $\Delta_k=1-\Phi_{g_k(\mathbf{x}_k)}(\theta_k)$.
\end{proof}

Next, we relate the sample requirements for the reach tube to those for the reach sets at the individual time steps.

\begin{prop}\label{prop:booles_relate_DKW}
    For any $\epsilon_k>0$, $k=0,\ldots,T$, the following inequality holds
    \begin{align}\label{eq:booles_error_to_DKW}
        &P\left(\sup_{\theta}\left|\sum_{k=0}^T (\Phi_{g_k(\mathbf{x}_k)}(\theta_k) - \hat\Phi_{g_k(\mathbf{x}_k)}(\theta_k))\right|> \epsilon\right)\leq\nonumber\\
        &\hspace{2in}\sum_{k=0}^T P\left(\sup_{\theta_k} |\hat\Phi_{g_k(\mathbf{x}_k)}(\theta_k) - \Phi_{g_k(\mathbf{x}_k)}(\theta_k)| > \epsilon_k\right),
    \end{align}
    where $\epsilon = \sum_{k=0}^T \epsilon_k$ and $\theta = [\theta_0\cdots\theta_T]^{\mathsf{T}}$.
\end{prop}
\begin{proof}
For every $\theta$, the triangle inequality gives
\begin{equation*}
\Bigl|\sum_{k=0}^{T}\bigl(\Phi_{g_k(\mathbf{x}_k)}(\theta_k)-\hat\Phi_{g_k(\mathbf{x}_k)}(\theta_k)\bigr)\Bigr|\leq\sum_{k=0}^{T}\sup_{\theta_k}\bigl|\Phi_{g_k(\mathbf{x}_k)}(\theta_k)-\hat\Phi_{g_k(\mathbf{x}_k)}(\theta_k)\bigr|.
\end{equation*}
The event on the left-hand side of~\eqref{eq:booles_error_to_DKW} therefore implies that the right-hand side exceeds $\epsilon=\sum_{k=0}^{T}\epsilon_k$, and hence that the $k$-th supremum exceeds $\epsilon_k$ for at least one $k$.
Boole's inequality applied to the union of these $T+1$ events gives~\eqref{eq:booles_error_to_DKW}.
\end{proof}

\begin{corr}\label{corr:sample_DKW}
    Under the conditions of Proposition~\ref{prop:booles_relate_DKW}, and $2\cdot\mathrm{exp}(-2N\epsilon_k^2)\leq\beta_k$ for every $k= 0,\ldots,T$, the inequality
    \begin{align}\label{eq:boole_DKW}
        P\left(\sup_{\theta}\left|\sum_{k=0}^T (\Phi_{g_k(\mathbf{x}_k)}(\theta_{k}) - \hat\Phi_{g_k(\mathbf{x}_k)}(\theta_{k}))\right|> \epsilon\right)\leq\sum_{k=0}^T 2 \mathrm{e}^{-2N\epsilon_k^2}\leq \sum_{k=0}^T \beta_k
    \end{align}
    holds, where $\beta = \sum_{k=0}^T\beta_k$, $\epsilon = \sum_{k=0}^T \epsilon_k$, and $\theta = [\theta_0\cdots\theta_T]^{\mathsf{T}}$.
\end{corr}

\begin{proof}
    The inequality follows from~\eqref{eq:DKW} and \eqref{eq:booles_error_to_DKW}, the latter of which holds under the conditions of Proposition~\ref{prop:booles_relate_DKW}.
\end{proof}

The error and confidence are allocated across the time horizon through $\epsilon_k>0$ and $\beta_k>0$ with $\sum_{k=0}^{T}\epsilon_k=\epsilon$ and $\sum_{k=0}^{T}\beta_k=\beta$ (Section~\ref{sec:allocation}), and determine the number of trajectory samples,
\begin{equation}
\label{eq:sampleBoundDKW_Traj}
N \geq \max_{k=0,\ldots,T}\left\lceil -\frac{1}{2\epsilon_k^2}\ln\left(\frac{\beta_k}{2}\right)\right\rceil.
\end{equation}
The accuracy of the reach tube then follows from the empirical reach set probabilities.
\begin{corr}\label{corr:estimate_tube_prob}
    Under the conditions of Proposition~\ref{prop:boole_mult_CDF} and for user specified $\Delta\in(0,1)$ and $\Delta_k\geq 0$, $k=0,\ldots,T$, such that $\sum_{k=0}^T \Delta_k = \Delta$, if
    \begin{equation}\label{eq:boole_enforcement}
        1- \sum_{k=0}^{T}(1-\hat\Phi_{g_k(\mathbf{x}_{k})}(\theta^*_k)) \geq 1 - \sum_{k=0}^T \Delta_k, 
    \end{equation}
    for some $\theta^{*} = [\theta^{*}_0\cdots\theta^{*}_T]^{\mathsf{T}}$, then, under the conditions of Corollary~\ref{corr:sample_DKW}, the following bound holds with confidence at least $1-\beta$ over the trajectory samples:
    \begin{align}\label{eq:joint_ub}
    &\Phi_{g_0(\mathbf{x}_{0}),\hdots,g_k(\mathbf{x}_{k}),\hdots,g_T(\mathbf{x}_{T})}(\theta^{*}_0,\hdots,\theta^{*}_T) \geq \max\Bigg\{0,1- \sum_{k=0}^{T}(1-\Phi_{g_k(\mathbf{x}_{k})}(\theta^{*}_k))\Bigg\}\nonumber\\ 
    &\hspace{0.25in}\geq \max\left\{0,1- \sum_{k=0}^{T}(1-\hat\Phi_{g_k(\mathbf{x}_{k})}(\theta^{*}_k)) - \epsilon\right\}\geq \max\left\{0,1 - \Delta - \epsilon\right\}.
    \end{align}
\end{corr}
\begin{proof}
    The result follows from \eqref{eq:booles_multivar_CDF}, the confidence guarantee in \eqref{eq:boole_DKW}, and \eqref{eq:boole_enforcement}, together with the non-negativity of the joint CDF.
\end{proof}

Corollary~\ref{corr:estimate_tube_prob} certifies the reach tube at accuracy $\max\{0,1-\Delta-\epsilon\}$ with confidence at least $1-\beta$, so a user chooses the error $\epsilon$ and sets $\Delta$ so that $1-\Delta-\epsilon$ meets the desired accuracy.
For fixed sublevel set functions and time-varying violation allocations, Algorithm~\ref{alg:reach_tube_DKW} selects each level as the empirical quantile at $1-\Delta_k$, the smallest level that satisfies its empirical constraint.

\begin{algorithm}[t!]
\caption{Reach Tubes via Reach Set CDF Root Finding}
\label{alg:reach_tube_DKW}
\begin{algorithmic}[1]
\REQUIRE Error, $\epsilon$, Confidence, $\beta$; Probability of violation, $\Delta$; Sublevel set functions, $\{g_k\}_{k=0}^T$; Time horizon, $T$; Time-varying allocations, $\{(\Delta_k,\beta_k,\epsilon_k)\}_{k=0}^{T}$.
\ENSURE Set modification, $\theta^* = [\theta^*_0\cdots\theta^*_T]^{\mathsf{T}}$
\STATE Check that $\Delta_k\geq0$, $\beta_k>0$, and $\epsilon_k>0$ for $k=0,\ldots,T$, with $\sum_{k=0}^{T}\Delta_k=\Delta$, $\sum_{k=0}^{T}\beta_k=\beta$, and $\sum_{k=0}^{T}\epsilon_k=\epsilon$.
\STATE Determine the number of trajectory samples, $N$, via \eqref{eq:sampleBoundDKW_Traj}.
\STATE Draw $N$ independent trajectory samples, $\{x^{(i)}_k\}_{k=0}^{T}$, $i=1,\ldots,N$.
\FOR{$k\in\{0,\hdots,T\}$}
\STATE With $\{x^{(i)}_k\}_{i=1}^{N}$, compute \eqref{eq:empirical_CDF_set} and determine $\theta_k^*$ using \eqref{eq:root_finding}, with $\Delta$ replaced by $\Delta_k$.
\ENDFOR
\RETURN $\theta^* = [\theta^*_0\cdots\theta^*_T]^{\mathsf{T}}$
\end{algorithmic}
\end{algorithm}

\subsubsection{Allocation Strategies for DKW}\label{sec:allocation}

The choices of $\epsilon_k$ and $\beta_k$ determine the number of trajectory samples via~\eqref{eq:sampleBoundDKW_Traj}, whereas the choice of $\Delta$ constrains the levels.
The simplest choice is to divide both budgets evenly across the time horizon, $\epsilon_k=\epsilon/(T+1)$ and $\beta_k=\beta/(T+1)$, for which \eqref{eq:sampleBoundDKW_Traj} becomes
\begin{equation}
\label{eq:equalAllocSamples}
    N \geq \left\lceil\frac{(T+1)^2}{2\epsilon^2}\ln\left(\frac{2(T+1)}{\beta}\right)\right\rceil.
\end{equation}
Among allocations satisfying these budgets, this choice also requires the fewest trajectory samples.
At an optimum, the requirements $\ln(2/\beta_k)/(2\epsilon_k^2)$ must be equal across time steps, since otherwise the error or confidence budget can be shifted from a time with a smaller requirement to the maximizing one.
Imposing equality and eliminating $\epsilon_k$ leaves the requirement $\left(\sum_{k=0}^{T}\sqrt{\ln(2/\beta_k)}\right)^2/(2\epsilon^2)$.
This quantity is minimized at $\beta_k=\beta/(T+1)$, because $\beta\mapsto\sqrt{\ln(2/\beta)}$ is convex on $(0,1)$.
The required number of trajectory samples therefore grows quadratically with the time horizon, up to a logarithmic factor.

The budget $\Delta$ need not be allocated across time, since the $\Delta_k$ enter \eqref{eq:boole_enforcement} only through their sum, which bounds the total empirical violation.
The levels are therefore the solution of the single optimization problem,
\begin{align}\label{opt:levelSelectionDKW}
    \underset{\theta\in\mathbb{R}^{T+1}}{\mathrm{min.}}\ \sum_{k=0}^{T}\theta_k,\quad \mathrm{s.t.} &\quad \sum_{k=0}^{T}\left(1-\hat\Phi_{g_k(\mathbf{x}_{k})}(\theta_k)\right)\leq\Delta,
\end{align}
for which the levels induced by equal allocation, $\Delta_k=\Delta/(T+1)$, form one feasible point.
The total violation budget is shared across the time horizon, thus a smaller level at one time step requires a larger level at another.
Whether such an exchange reduces the volume of the tube depends on how each set grows with its level, $\theta_k$, so we treat $\sum_{k=0}^{T}\theta_k$ as a proxy and report tube volume separately in Section~\ref{sec:Example}.
Let $m_k$ be the number of evaluations $g_k(x_k^{(i)})$, $i=1,\ldots,N$, that exceed $\theta_k$ at time step $k$, so that the constraint in~\eqref{opt:levelSelectionDKW} reads $\sum_{k=0}^{T}m_k\leq\lfloor N\Delta\rfloor$.
At an optimum, $\theta_k$ is the $(N-m_k)$-th smallest evaluation at time step $k$, so excluding one further evaluation lowers $\theta_k$ by the gap between consecutive sorted evaluations.
When the gaps are non-increasing at each time step, the problem is solved by assigning the $\lfloor N\Delta\rfloor$ available exclusions to the largest gaps, and otherwise by dynamic programming over the same sorted evaluations.
We select $\theta$ after observing these evaluations, which is permitted because the CDF bounds in Corollary~\ref{corr:sample_DKW} hold over all sublevel set values, so Corollary~\ref{corr:estimate_tube_prob} provides accuracy $1-\Delta-\epsilon$ with confidence $1-\beta$ at any feasible point of \eqref{opt:levelSelectionDKW}.
The same does not hold for the sublevel set functions, or for $\epsilon_k$ and $\beta_k$, which we fix independently of the trajectories used to select the levels, and this selection does not reduce the conservatism of Boole's inequality, which we will examine in Section~\ref{sec:conservatism}.

\subsection{Computational Complexity and Practical Trade-offs}\label{sec:complexity}

For a fixed number $N$ of trajectory samples, selecting the levels requires $O((T+1)N)$ operations for the scenario sample maxima and $O((T+1)N\log N)$ for the DKW empirical quantiles, which sort the $N$ evaluations at each time step, so both scale linearly with the time horizon.
When $N$ is chosen to meet a prescribed trajectory-level accuracy and confidence, its own growth with the time horizon, through $n_\theta=T+1$ in~\eqref{eq:scenarioSamples} and through the allocations in~\eqref{eq:sampleBoundDKW_Traj}, must also be accounted for.

When the number of trajectory samples is fixed, for example at the scenario requirement $N_{\mathrm{sc}}$, the a priori DKW bound gives the error that these samples support at a prescribed confidence.

\begin{corr}\label{corr:epsFromScenario}
    For a time horizon, $T$, confidence, $1-\beta$, and probability of violation, $\Delta$, define $N_{\mathrm{sc}}$ according to \eqref{eq:scenarioSamples}.
    Then, with confidence at least $1-\beta$, the sum of the uniform CDF errors across the time horizon is at most $\epsilon$ whenever
    \begin{equation}
        \epsilon \geq \sum_{k=0}^T \sqrt{\frac{\ln{(2/\beta_k)}}{2N_{\mathrm{sc}}}},
    \end{equation}
    provided $\Delta = \sum_{k=0}^T \Delta_k$ and $\beta = \sum_{k=0}^T \beta_k$. 
\end{corr}
\begin{proof}
By the DKW inequality, the uniform absolute CDF error at time $k$ exceeds $\epsilon_k=\sqrt{\ln(2/\beta_k)/(2N_{\mathrm{sc}})}$ with probability at most $\beta_k$.
Boole's inequality therefore ensures that the sum of these errors is at most $\sum_{k=0}^{T}\epsilon_k\leq\epsilon$ with confidence at least $1-\sum_{k=0}^{T}\beta_k=1-\beta$.
\end{proof}

A practical advantage of the DKW approach is that, for fixed sublevel set functions and prescribed error and confidence allocations, its CDF bounds hold over all sublevel set values.
These bounds allow us to compare feasible violation allocations over time steps and recompute the corresponding levels using the same stored trajectories, while retaining the prescribed trajectory-level accuracy and confidence.
The scenario construction does not offer this, since its levels are the sample maxima and its tube is certified at the accuracy and confidence its trajectory samples were drawn for.

Conformal prediction-based reachability also selects a single level from sampled trajectories, calibrated at one prescribed accuracy~\cite{tebjou2023,hashemi2024shift}, which does not by itself justify choosing that accuracy after observing the calibration data.
The DKW bands hold over all levels at once, and conformal guarantees that hold simultaneously over all accuracies~\cite{sarkar2023} could support such a selection, which we leave for future work.

\subsubsection{Conservatism of Boole’s Inequality}\label{sec:conservatism}

The DKW construction certifies the reach tube by combining statements about the reach set CDFs at the individual time steps, and Boole's inequality relates the two in Proposition~\ref{prop:set_to_tube} and Proposition~\ref{prop:boole_mult_CDF}.
The scenario construction does not incur this conservatism, since \eqref{opt:levelSetScenarioTube} constrains the trajectory containment event in \eqref{eq:reach_tube_prob} directly.
Let $E_k=\{\omega\in\Omega: g_k(\mathbf{x}_k(\omega))>\theta^{*}_{k}\}$ denote the event that the state lies outside the sublevel set at time step $k$, and $N_{\mathrm{ex}}=\sum_{k=0}^{T}\mathbf{1}_{E_k}$ the number of time steps at which a trajectory lies outside its set, so that the trajectory lies in the reach tube exactly when $N_{\mathrm{ex}}=0$.
Boole's inequality bounds $\mathbb{P}\left(\bigcup_{k=0}^{T}E_k\right)$ from above by $\sum_{k=0}^{T}\mathbb{P}(E_k)=\mathbb{E}[N_{\mathrm{ex}}]$, which counts a trajectory that lies outside at several time steps once for each of them, so the two differ by the factor
\begin{equation}
\label{eq:booleFactor}
    \kappa = \frac{\sum_{k=0}^{T}\mathbb{P}(E_k)}{\mathbb{P}\left(\bigcup_{k=0}^{T}E_k\right)}
    = \frac{\mathbb{E}[N_{\mathrm{ex}}]}{\mathbb{P}(N_{\mathrm{ex}}\geq1)}
    = \mathbb{E}\left[N_{\mathrm{ex}}\mid N_{\mathrm{ex}}\geq1\right],
\end{equation}
since $\bigcup_{k=0}^{T}E_k=\{N_{\mathrm{ex}}\geq1\}$ and $N_{\mathrm{ex}}$ vanishes outside it.
The factor $\kappa$ therefore lies in $[1,T+1]$, since a trajectory that lies outside at all does so at one to $T+1$ time steps.
It equals one when the exit events are disjoint, so that Boole's inequality is exact, and attains $T+1$ when the events coincide.
For a prescribed accuracy $1-\Delta$, the levels obtained through Proposition~\ref{prop:set_to_tube} are then larger than necessary, and the reach tube has greater volume.
Strong dependence among the states makes the events $E_k$ more likely to coincide, which drives $\kappa$ toward $T+1$.
However, the events also depend on the sublevel sets, so dependence among the states is not the only factor that influences $\kappa$.
Changing the violation allocation changes the level set of interest, and with them which trajectories which lie outside and at how many time steps, so the choices examined in Section~\ref{sec:allocation} also change $\kappa$.
This conservatism is distinct from the error $\epsilon$, which accounts for the difference between the empirical and true cumulative distribution functions rather than for the overlap of these events.
Bounds that use the dependence among the states directly, rather than combining statements at the individual time steps, remain a direction for future work.

\section{Initializing Sublevel Set Parameterization Over the Time Horizon}\label{sec:initialization}

\begin{figure}[ht!]
    \centering
    \includegraphics[width=\linewidth]{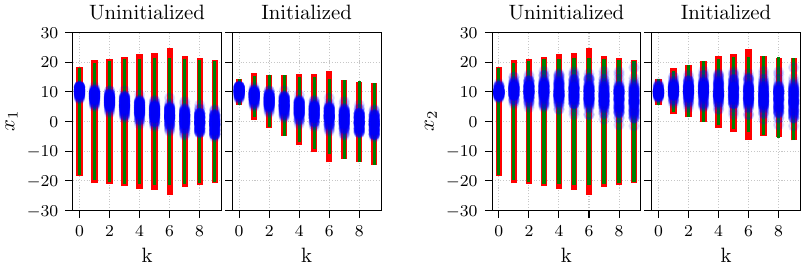}
    \vspace{-24pt}
    \caption{Projections of the reach tubes of Example~\ref{ex:linear} over time steps $k$ for 2-norm balls centered at the origin (uninitialized) and at the propagated mean (initialized).}
    \label{fig:gaussian_linear_ball}
\end{figure}

The sublevel set functions over the horizon can greatly influence the volume of the resulting reachable sets and tubes, as the following example shows.
\begin{ex}\label{ex:linear}
    Consider the following nominal, linear system with $x\in\mathbb{R}^2$,
    \begin{equation}
    \dot x = 
        \begin{bmatrix}
            -0.7 & -1.0\\
             1.0 & -0.7
        \end{bmatrix}x,
    \end{equation}
    taken from~\cite{dietrich2025data}.
    With a zero-order hold (ZOH) at a sampling interval of $\Delta T = 0.1$, the system takes a form similar to \eqref{eq:system},
    \begin{equation}\label{eq:linear_transformation_ex}
        \mathbf{x}_{k+1} = A\mathbf{x}_k + \mathbf{w}_k,
    \end{equation}
    with some perturbation $\mathbf{w}_k\sim \mathbb{P}_{\mathbf{w}_k}$.
    The time horizon is $T=9$, with initial state from  $\mathbf{x}_0\sim \mathbb{P}_{\mathbf{x}_0}$.
    We consider the following sequence of sublevel set functions, $\{g_k\}_{k=0}^T$, where $g_k(x_k;c_k,r_k) = \|x_k -c_k\|_2 - r_k$ represents a 2-norm ball with center, $c_k\in\mathbb{R}^2$, and radius, $r_k\in\mathbb{R}$.
Let the initial and disturbance distributions be Gaussians, that is, $P_{\mathbf{x}_0} = \mathcal{N}(\mu_{\mathbf{x}_0},\Sigma_{\mathbf{x}_0})$ and $P_{\mathbf{w}_k} = \mathcal{N}(\mu_{\mathbf{w}_k},\Sigma_{\mathbf{w}_k})$, where $\mu_{\mathbf{x}_0} = [10\ 10]^{\textsf{T}}$,  $\Sigma_{\mathbf{x}_0} = I_{2\times 2}$, $\mu_{\mathbf{w}_k} = [0\ 0]^{\textsf{T}}$, and $\Sigma_{\mathbf{w}_k} = \begin{bmatrix}
    1 & 0.5\\ 0.5 & 2.0
\end{bmatrix}$.
\end{ex}
We compare centers at the origin, $c_k=[0\ 0]^{\textsf{T}}$, with centers at the propagated mean, $c_k=\mu_{\mathbf{x}_k}$ with $\mu_{\mathbf{x}_{k+1}}=A\mu_{\mathbf{x}_k}+\mu_{\mathbf{w}_k}$, which is exact for this linear system, and set the radii to $r_k=2.0$ for both.
The tubes centered at the origin have volumes 14,382 for the scenario approach and 13,167 for the DKW approach, against 4,312 and 3,836 for the tubes centered at the mean (Figure~\ref{fig:gaussian_linear_ball}).

\subsection{Sublevel Set Function Initialization Scheme}

Centering the sets on the mean, or on another measure of central tendency, does not always yield minimum-volume reach sets or tubes.
\begin{rem}
    The volume of the resulting reach sets and tubes depends critically on how well the sublevel sets of the chosen sublevel set functions align with the high-density regions of the underlying probability measures of the state. 
\end{rem}
When the sublevel sets are poorly aligned, their levels must increase to capture the required probability mass, inflating the volume, as is known for minimum-volume level sets of probability measures~\cite{scott2005learning}.
Scenario optimization can also position the set, with a priori~\cite{pmlr-v120-devonport20a} or a posteriori~\cite{dietrich2025data} guarantees, but remains restricted by the sublevel set function class and adds terms to the sample complexity.

\begin{algorithm}[ht!]
\caption{Sublevel Set Function Initialization with Samples}
\label{alg:intialization_empirical}
\begin{algorithmic}[1]
\REQUIRE Sublevel set functions with center, $c_k$, $\{g_k(\cdot; c_k)\}_{k=0}^T$; Time horizon, $T$; System, \eqref{eq:system}; Initial distribution, $\mathbb{P}_{\mathbf{x}_0}$; Disturbance distribution, $\mathbb{P}_{\mathbf{w}_k}$; Number of set initialization trajectories, $N_{\mathrm{init}}$.
\ENSURE Sublevel set functions with modified center, $\{\hat c_k\}_{k=0}^T$.
\STATE Draw $N_{\mathrm{init}}$ independent set initialization trajectories over the horizon $T$.
\FOR{$k\in\{0,\hdots,T\}$}
\STATE Compute mean via $\hat\mu_{k} = \frac{1}{N_{\mathrm{init}}}\sum_{i=1}^{N_{\mathrm{init}}} x^{(i)}_k$. 
\STATE Set $\hat c_{k} = \hat\mu_{k}$.
\ENDFOR
\end{algorithmic}
\end{algorithm}

For sublevel set functions parameterized by centers $c_k$, $k=0,\hdots,T$, Algorithm~\ref{alg:intialization_empirical} initializes the centers with the empirical mean of $N_{\mathrm{init}}$ set initialization trajectories of~\eqref{eq:system}.
This is the default approach for black-box systems, since it requires only trajectory samples.
The set initialization trajectories must be independent of the trajectory samples subsequently used to select and certify the levels, and the sample guarantees in Sections~\ref{sec:scenario} and~\ref{sec:dkw} apply to this subsequent selection of the levels, rather than to the accuracy of the estimated centers.
When a model is available, the centers can instead be propagated through the dynamics at the mean, $\hat c_0=\mu_{\mathbf{x}_0}$ and $\hat c_{k+1}=f_k(\hat c_k,\mu_{\mathbf{w}_k})$, which is the mean propagated by the linearization of~\eqref{eq:system} about $(\hat c_k,\mu_{\mathbf{w}_k})$ and is exact for linear systems such as Example~\ref{ex:linear}.
For nonlinear systems, this propagation of the mean is an approximation.
When the population mean is undefined, as for a Cauchy distribution~\cite[Sec. 5.1]{sivaramakrishnan2025saver}, another measure of central tendency, such as the median, can initialize the centers, as we do in Section~\ref{sec:heavyTail}.

\section{Examples}\label{sec:Example}

We evaluate the scenario and DKW constructions of Algorithms~\ref{alg:scenarioReach} and~\ref{alg:reach_tube_DKW} on systems of increasing complexity, and compare them against reach tubes produced by other methods.
Both constructions and all examples are implemented in Python with NumPy and PyTorch, run on an M4 Max CPU with 48~GB of RAM, and available at \url{https://github.com/vigsiv/SAVER-Toolbox}.

The scenario and DKW constructions do not restrict the form of the sublevel set functions, provided they can be evaluated on sampled trajectories.
For simplicity, the examples that follow use sublevel set functions representing 2-norm balls unless stated otherwise,
\begin{equation}
    g_k(x_k;c_k,r_k) = \|x_k -c_k\|_2 - r_k,
\end{equation}
with center $c_k\in\mathcal{X}$ and $r_k\in\mathbb{R}$.
All radii, $r_k$, are initialized to 2.0.
The volume of the modified set at time step $k$ is,
\begin{equation}\label{eq:vol_l2}
V_{n,k}^{(l_2)} = \frac{\pi^{n/2}}{\Gamma\!\left(\frac{n}{2}+1\right)}\,\left(r_k+\theta^{*}_k\right)^n. 
\end{equation}
For Section~\ref{sec:mixedMono}, the sublevel set functions are intervals,
\begin{equation}\label{eq:intervalLevel}
g_k(x_k;a_k,b_k) = \left| x_k - \frac{a_k+b_k}{2} \right| - \frac{b_k-a_k}{2},
\end{equation}
where $a_k,b_k\in\mathbb{R}$ are the bounds on the intervals, with volume $b_k-a_k$.
The volume of a reach tube is the sum of the volumes of its sets over the time horizon.

\subsection{Heavy-Tailed Additive Noise on a Linear System}\label{sec:heavyTail}

\begin{figure}[ht!]
    \centering
    \includegraphics[width=\linewidth]{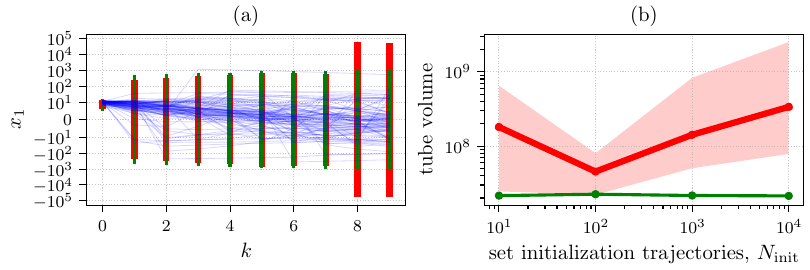}
    \vspace{-24pt}
\caption{Example~\ref{ex:linear} with a multivariate Cauchy disturbance at accuracy $0.90$ and confidence $0.99$. (a) Projections of the reach tube onto $x_1$ for one set of trajectories with $N_{\mathrm{init}}=10^4$, with 100 test trajectories in blue, on a symmetric logarithmic scale. (b) Median tube volume across 20 sets against $N_{\mathrm{init}}$, with the 25th to 75th percentiles shaded.}
    \label{fig:heavyTail}
\end{figure}

We revisit Example~\ref{ex:linear} with a heavy-tailed disturbance to compare the two constructions and to examine the sample-based initialization of Algorithm~\ref{alg:intialization_empirical}, keeping its system matrix $A$, time horizon $T$, and initial distribution $\mathbb{P}_{\mathbf{x}_0}$.
We replace the Gaussian disturbance with a multivariate Cauchy distribution with the location and scale parameters of Example~\ref{ex:linear}, generated as $\mathbf{w}_k=\mu_{\mathbf{w}_k}+\mathbf{z}_k/\sqrt{\mathbf{u}_k}$, where $\mathbf{z}_k\sim\mathcal{N}(0,\Sigma_{\mathbf{w}_k})$ and $\mathbf{u}_k$ is a chi-squared random variable with one degree of freedom, independent of $\mathbf{z}_k$.
Since the population mean is undefined, we initialize the centers with Algorithm~\ref{alg:intialization_empirical} using the componentwise empirical median in place of the empirical mean.
We prescribe accuracy $0.90$ with confidence $1-\beta=0.99$ for both constructions, that is, $\Delta=0.10$ for the scenario construction and $\Delta=0.05$ with $\epsilon=0.05$ for the DKW construction, so that \eqref{eq:scenarioSamples} requires $232$ trajectory samples and \eqref{eq:equalAllocSamples} requires $152,019$.
We select the DKW levels by \eqref{opt:levelSelectionDKW}, which reduces the tube volume by a factor of $1.6$ relative to equal allocation on the same trajectory samples.
For $N_{\mathrm{init}}=10$, $10^2$, $10^3$, and $10^4$, we repeat the construction over 20 independently sampled sets of trajectories, each with its own set initialization trajectories, trajectory samples, and 100,000 independent test trajectories, and report medians across the sets, with the Gaussian disturbance of Example~\ref{ex:linear} as a reference.

In Figure~\ref{fig:heavyTail}(a), the scenario levels are the largest evaluations of $g_k$, set at each time step by the most extreme sampled trajectory, whereas the DKW levels are empirical quantiles at $1-\Delta_k$, which leave the most extreme trajectory samples outside the set by construction.
The scenario tube is smaller at eight of the ten time steps, but at time steps 8 and 9, where the 232 trajectory samples include an extreme trajectory, its levels are up to 60 times larger, and the tube has volume $2.14\times10^{10}$ against $1.97\times10^{7}$ for the DKW construction.
Across the 20 sets, the median volume is $3.37\times10^{8}$ for the scenario construction and $2.13\times10^{7}$ for the DKW construction, a factor of $15.8$, against $2{,}264.6$ and $1{,}976.3$ for the Gaussian disturbance.
The median empirical accuracy on the test trajectories is $0.989$ and $0.986$, and both constructions attain the prescribed $0.90$ in every set, so the constructions differ in volume alone.

In Figure~\ref{fig:heavyTail}(b), the median DKW volume varies by less than $5$ percent from $N_{\mathrm{init}}=10$ to $10^4$, and the median scenario volume varies within its own 25th to 75th percentiles, so $N_{\mathrm{init}}$ does not drive the volume when the levels are set by the tail of the state distribution.
The variability across sets separates the two constructions.
For the Cauchy disturbance, the 25th and 75th percentiles differ by a factor of $32$ for the scenario construction, from $7.8\times10^{7}$ to $2.5\times10^{9}$, and by a factor of $1.07$ for the DKW construction, from $2.06\times10^{7}$ to $2.21\times10^{7}$, at every $N_{\mathrm{init}}$, against $1.10$ and $1.01$ for the Gaussian disturbance.
The scenario level is a sample maximum, whose distribution under a Cauchy disturbance has no finite mean and a relative spread that does not decrease with the number of trajectory samples, whereas the DKW level is an empirical quantile at a fixed probability, which concentrates as the number of trajectory samples grows.
The DKW construction requires $655$ times as many trajectory samples, which cost $74$~ms of simulation and $0.42$~s of level selection per set on this system, but returns a reach tube whose volume is predictable across sets.

\subsection{Closed-Loop Neural Network Controller Benchmark: Ball and Beam}\label{sec:nnTube}

We apply both constructions to the ball and beam system of~\cite{hauser1992nonlinear}, with states position, $r$, velocity, $\dot r$, beam angle, $\alpha$, and beam angle rate, $\dot \alpha$, and torque as the control input from a neural network controller with 6 layers and 106 neurons~\cite{dutta2019sherlock}.
We discretize the system in time with the Euler--Maruyama scheme,
\begin{equation}
    \mathbf{x}_{k+1} = \mathbf{x}_{k} + \Delta T f(\mathbf{x}_k,\text{NN}(\mathbf{x}_k)) + \mathbf{w}_k,
\end{equation}
where $\mathbf{u}_k = \text{NN}(\mathbf{x}_k)$, and the initial state and the disturbance follow multivariate Student's $t$ distributions with five degrees of freedom, $\mathbf{x}_0\sim\mathcal{T}_5(\mu_{\mathbf{x}_0},\Sigma_{\mathbf{x}_0})$ and $\mathbf{w}_k\sim\mathcal{T}_5(\mu_{\mathbf{w}_k},\Sigma_{\mathbf{w}_k})$, generated as in Section~\ref{sec:heavyTail} with $\nu=5$.
To avoid numerical stability issues, we simulate at $\Delta T = 0.002$~s and retain trajectory data at $\Delta T = 0.02$~s over a time horizon $T=99$.

The locations are $\mu_{\mathbf{x}_0} = [0.5\ 0.5\ 0.5\ 0.5]^{\textsf{T}}$ and $\mu_{\mathbf{w}_k} = [0\ 0\ 0\ 0]^{\textsf{T}}$, and the shape matrices are $\Sigma_{\mathbf{x}_0} = \mathrm{diag}(0.0015,0.0015,0.0015,0.00024)$ and $\Sigma_{\mathbf{w}_k} = \mathrm{diag}(6\times 10^{-5},6\times 10^{-4},6\times 10^{-5},6\times10^{-4})$.
We initialize the centers with Algorithm~\ref{alg:intialization_empirical} from $N_{\mathrm{init}}=100$ set initialization trajectories, independent of those used to select and certify the levels, and prescribe accuracy $0.85$ with confidence $1-\beta=0.9$ for both constructions, that is, $\Delta=0.15$ for the scenario construction and $\Delta=0.05$ with $\epsilon=0.1$ for the DKW construction, so that \eqref{eq:scenarioSamples} requires $1,079$ trajectory samples and \eqref{eq:equalAllocSamples} requires $3,800,452$.
We select the DKW levels with equal allocation of $\Delta$ across the time horizon as in Algorithm~\ref{alg:reach_tube_DKW}, since solving \eqref{opt:levelSelectionDKW} exactly is impractical at this number of trajectory samples.
Simulating the trajectory samples takes $0.04$~s and $89$~s, and the tubes of 2-norm balls have volumes $34,224.6$ for the scenario construction and $15,389.2$ for the DKW construction (Table~\ref{tab:geometry}), since the scenario construction ensures the guarantee via the worst-case samples, whereas DKW ensures it via empirical quantiles.
On 20,000 independent test trajectories, the empirical accuracy is $0.995$ for the scenario construction and $0.998$ for the DKW construction against the prescribed $0.85$.
The factor $\kappa$ of \eqref{eq:booleFactor} is $24.0$ for the DKW tube, so a trajectory that leaves the tube does so at 24 time steps on average, and Boole's inequality overstates the probability of leaving the tube by that factor.

\subsubsection{Effect of Sublevel Set Geometry on Tube Volume}\label{sec:geometry}

\begin{figure}[ht!]
    \centering
    \includegraphics[width=\linewidth]{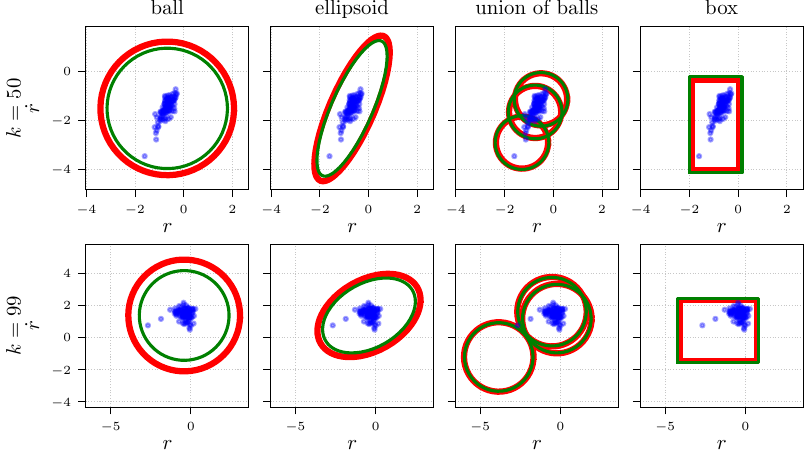}
    \vspace{-18pt}
    \caption{Projections onto $(r,\dot r)$ of the ball and beam reach tubes for the four sublevel set geometries of Table~\ref{tab:geometry} at time steps 50 and 99, with 100 test trajectories in blue.}
    \label{fig:geometry}
\end{figure}

\begin{table}[ht!]
    \centering
    \caption{Tube volume and empirical accuracy on 20,000 test trajectories for four sublevel set geometries on the ball and beam system, at accuracy $0.85$ with confidence $0.9$, with the factor $\kappa$ of~\eqref{eq:booleFactor} for the DKW tube and the time to fit each geometry from the 100 set initialization trajectories. The volume of the union of balls is a Monte Carlo estimate with its standard error.}
    \label{tab:geometry}
    \small
    \setlength{\tabcolsep}{4pt}
    \begin{tabular}{lrrrrrr}
        \hline
        & \multicolumn{2}{c}{Scenario} & \multicolumn{3}{c}{DKW} & \\
        Geometry & Volume & Accuracy & Volume & Accuracy & $\kappa$ & Fit (ms) \\
        \hline
        Ball & $34{,}224.6$ & $0.995$ & $15{,}389.2$ & $0.998$ & $24.0$ & $0.06$ \\
        Ellipsoid & $551.7$ & $0.991$ & $371.5$ & $0.997$ & $19.4$ & $2.1$ \\
        Union of balls & $6{,}314.1\pm4.7$ & $0.990$ & $4{,}924.5\pm3.6$ & $0.995$ & $9.4$ & $38$ \\
        Box & $2{,}631.6$ & $0.983$ & $2{,}722.1$ & $0.997$ & $12.9$ & $0.17$ \\
        \hline
    \end{tabular}
\end{table}

We hold the system, the trajectory samples, the allocation, and the prescribed accuracy and confidence of Section~\ref{sec:nnTube} fixed, and compare the 2-norm ball with an ellipsoid, a union of three balls, and a box, fitted from the same 100 set initialization trajectories,
\begin{gather}
    g_k(x_k;c_k,W_k,r_k) = \sqrt{(x_k-c_k)^{\textsf{T}} W_k^{-1} (x_k-c_k)} - r_k,\label{eq:ellipsoidLevel}\\
    g_k(x_k;c_{k,1},c_{k,2},c_{k,3},r_k) = \min_{\ell=1,2,3}\|x_k-c_{k,\ell}\|_2 - r_k,\label{eq:unionLevel}\\
    g_k(x_k;a_k,b_k) = \max_{j=1,\ldots,n}\left(\left|x_{k,j}-\frac{a_{k,j}+b_{k,j}}{2}\right|-\frac{b_{k,j}-a_{k,j}}{2}\right).\label{eq:boxLevel}
\end{gather}
For the ellipsoid~\eqref{eq:ellipsoidLevel}, $W_k$ is the empirical covariance of the set initialization trajectories at time step $k$, scaled to unit determinant so that the modified set has the volume \eqref{eq:vol_l2} of the ball.
The centers of the union of balls~\eqref{eq:unionLevel} are the empirical means of three clusters of the set initialization trajectories at time step $k$, and the volume of its modified set, which is nonconvex in general, is estimated by Monte Carlo with 200,000 samples per time step.
For the box~\eqref{eq:boxLevel}, which extends \eqref{eq:intervalLevel} to $n$ dimensions, $a_k,b_k\in\mathbb{R}^n$ are the componentwise minimum and maximum of the set initialization trajectories at time step $k$, and $x_{k,j}$, $a_{k,j}$, and $b_{k,j}$ denote the $j$th components of $x_k$, $a_k$, and $b_k$.
The centers of the ball and the ellipsoid come from Algorithm~\ref{alg:intialization_empirical}, all radii are initialized to 2.0, and every tube is evaluated on the same 20,000 test trajectories.

Every geometry attains the prescribed accuracy of $0.85$ (Table~\ref{tab:geometry}), so the geometry changes the volume alone.
The ellipsoid yields the smallest tube for both constructions, $62$ and $41$ times smaller than the ball, since at time step 50 in Figure~\ref{fig:geometry} the trajectories lie along a diagonal in $(r,\dot r)$ that the ball covers only by growing in every direction, whereas the ellipsoid follows it.
The box is $13$ and $5.7$ times smaller than the ball.
The union of balls is $5.4$ and $3.1$ times smaller than the ball, and its three balls share one radius, so that a center placed by a few outlying set initialization trajectories, as at time step 99, adds a ball that few test trajectories visit.
Neither construction changes for the nonconvex union of balls, since both evaluate the sublevel set functions on the trajectory samples alone, and level selection takes at most $12$~ms for every geometry and construction, so the geometry adds negligible cost relative to the simulation of the trajectory samples.
The DKW tube is smaller than the scenario tube for the ball, the ellipsoid, and the union of balls, by factors of $2.2$, $1.5$, and $1.3$, and larger for the box by $3$ percent.
The scenario level is the largest of $1{,}079$ evaluations of $g_k$, which lies near their $0.999$ quantile on average, whereas equal allocation places each DKW level at the empirical quantile at $1-\Delta_k=0.9995$.
The DKW level lies above the scenario level at the early time steps and below it at 22 to 58 of the 100 time steps, depending on the geometry, and the sets at the later time steps dominate the tube volume.
The factor $\kappa$ ranges from $9.4$ to $24.0$ across the geometries on the same trajectory samples, so the sublevel sets alone change it by a factor of $2.6$, as noted in Section~\ref{sec:conservatism}.

\subsection{Reach Tubes for Non-Differentiable Simulators: TaxiNet}\label{sec:simulatorTube}

In many practical situations we may not have a model of the system, and the controller may depend on non-state information such as vision-based input.
TaxiNet is a neural network that predicts the heading angle and the cross-track position from a camera under the right wing of a Cessna 208B Grand Caravan taxiing at 5 m/s down runway 04 of Grant County International Airport~\cite{Katz2021}, which a proportional controller converts to the steering angle $\phi = -0.74p - 0.44\psi$, with $p$ the cross-track position and $\psi$ the heading angle.
Gaussian noise added to each pixel, $\mathbf{w}\sim\mathcal{N}(0,50)$, corrupts the downsampled image that is fed into TaxiNet, and the goal of the controller is to reach the centerline before 422 meters downrange.
The dynamics come from the X-Plane 11 simulator~\cite{xplane11}, so the uncertainty cannot be characterized mathematically.

\begin{figure}[t]
    \centering
    \includegraphics[width=\linewidth]{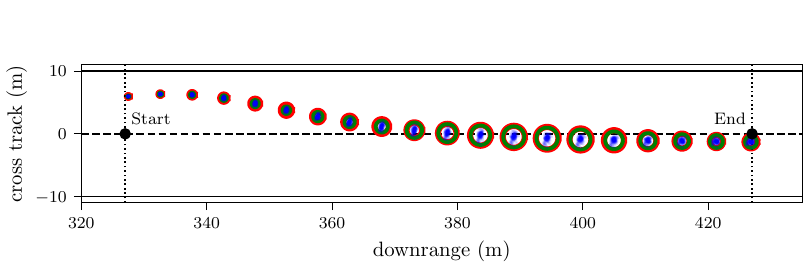}
    \vspace{-24pt}
    \caption{TaxiNet reach tubes on the runway from 390 recorded runs (blue). The scenario tube is certified at accuracy $0.9$ with confidence $0.99$, whereas the DKW levels certify each reach set at accuracy $0.892$, but not the tube, at this number of trajectory samples.}
    \label{fig:taxinet}
\end{figure}

We obtain 423 recorded runs of 20 time steps, $k=0,\ldots,19$, at about 20 seconds of simulation per run, so the number of trajectory samples is fixed by the recorded runs.
We initialize the sublevel set functions with Algorithm~\ref{alg:intialization_empirical} over the cross-track and downrange states from $N_{\mathrm{init}}=23$ of the runs, and reserve the remaining 400 runs for selecting and certifying the levels.
At accuracy $1-\Delta=0.9$ with confidence $1-\beta=0.99$, \eqref{eq:scenarioSamples} requires $N_{\mathrm{sc}}=390$ trajectory samples, which the reserved runs supply and which amount to $2.2$ hours of simulation, whereas the DKW construction requires more than $165,881$ by \eqref{eq:equalAllocSamples}, since $\Delta+\epsilon=0.1$ requires $\epsilon<0.1$, which amounts to over \textit{38 days} of simulation and nearly $400$ times the recorded runs.
The a priori bound establishes this before any simulation.
On the same $390$ trajectory samples, Corollary~\ref{corr:epsFromScenario} at confidence $0.99$ with $\beta_k=\beta/20$ gives a band of width $\epsilon_k=0.103$ at each time step, so each reach set is certified at accuracy $1-\Delta_k-\epsilon_k=0.892$ with $\Delta_k=\Delta/20$, jointly over the 20 time steps, but the bands sum to more than one, so the reach tube accuracy $\max\{0,1-\Delta-\epsilon\}$ of Corollary~\ref{corr:estimate_tube_prob} is zero.
The scenario tube has volume $107.0$~m$^2$ and the DKW tube $89.7$~m$^2$ (Figure~\ref{fig:taxinet}), selected in $0.2$~ms and $1.4$~ms.
With no recorded runs left for testing, the empirical accuracy on the certification runs is $1$ for the scenario tube, whose sets contain every trajectory sample by construction, and $0.985$ for the DKW tube, which leaves six of the $390$ runs outside.
The scenario construction is therefore preferable when simulation dominates the cost, and the DKW construction when trajectory samples are cheap or the state distribution is heavy-tailed as in Section~\ref{sec:heavyTail}.

\subsection{Probabilistically Robustifying and Comparison With Reach Tubes From Other Approaches}\label{sec:improveApproach}

\subsubsection{Stochastic Mixed-Monotonicity}\label{sec:mixedMono}

We improve and compare the reach tube estimates of~\cite{10886465}, which extends mixed-monotonicity to stochastic systems to generate intervals that contain the system trajectories with some probability, on the Clohessy-Wiltshire-Hill (CWH) example of~\cite[Sec. VI.A]{10886465}.
The probability $1-\Delta_k$ that each of their intervals contains the state starts at $0.95$ and decreases over the time horizon, so that their reach tube has accuracy $1-\Delta = 0$, a theoretical limitation that the stochastic mixed-monotone approach exchanges for rapid reach tube generation through the evolution of a mixed-monotone system.

\begin{figure}[t]
    \centering
    \includegraphics[width=\linewidth]{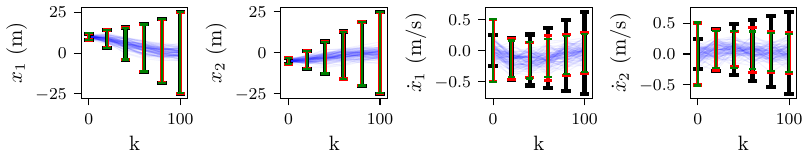}
    \vspace{-30pt}
    \caption{Interval reach tube of~\cite{10886465} (black), whose reach tube accuracy decays to zero over the time horizon, and the tubes certified from it at accuracy $0.95$.}
    \label{fig:MonotoneRevision}
    \vspace{-10pt}
\end{figure}

For $T=5$, we take their intervals as the sublevel set functions \eqref{eq:intervalLevel}, so no initialization is needed, and revise the tube to accuracy $1-\Delta = 0.95$ with $\beta = 0.01$, for which the DKW construction (Algorithm~\ref{alg:reach_tube_DKW}) with $\epsilon = 0.01$ requires 1,276,214 trajectory samples and the scenario construction (Algorithm~\ref{alg:scenarioReach}) requires 336 (Figure~\ref{fig:MonotoneRevision}).
After the mixed-monotone intervals, which take a negligible amount of time to generate, the scenario and DKW constructions take 0.1~ms and 371~ms, and their tubes have volumes $2.37\times 10^3$ and $2.30\times 10^3$, both well below the volume of the mixed-monotone tube, $7.79\times 10^3$.

\subsubsection{Conformal Prediction}

\begin{figure}[ht!]
    \centering
    \includegraphics[width=\linewidth]{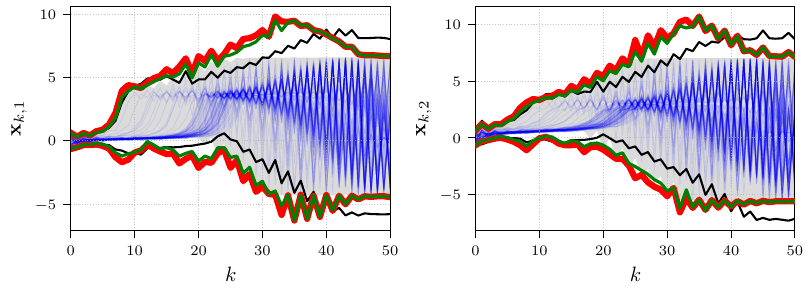}
    \vspace{-18pt}
    \caption{Bounds on $\mathbf{x}_{k,1}$ (left) and $\mathbf{x}_{k,2}$ (right) for the benchmark of~\cite{hashemi2024shift}, from the bounding boxes of their quantile-trained flowpipe (black) and the tubes certified from them at accuracy $0.95$, with 100 test trajectories in blue.}
    \label{fig:ddreach}
\end{figure}

\begin{table}[ht!]
    \centering
    \caption{Tubes for the benchmark of~\cite{hashemi2024shift} at accuracy $0.95$, with tube volume and empirical accuracy on 200,000 test trajectories over all 51 time steps. Their guarantee is marginal over the calibration trajectories, whereas the certified tubes hold with confidence $0.99$ over the trajectory samples.}
    \label{tab:ddreach}
    \begin{tabular}{llrrr}
        \hline
        Candidate & Construction & Trajectory samples & Volume & Accuracy \\
        \hline
        Quantile & Flowpipe box & -- & $4,340.5$ & $0.891$ \\
                         & Scenario & $1,760$ & $5,255.3$ & $0.993$ \\
                         & DKW & $13,337,557$ & $4,894.5$ & $0.990$ \\
        MSE & Flowpipe box & -- & $7,433.3$ & $0.922$ \\
                         & Scenario & $1,760$ & $5,299.7$ & $0.992$ \\
                         & DKW & $13,337,557$ & $4,925.2$ & $0.990$ \\
        \hline
    \end{tabular}
\end{table}

The conformal prediction approach of~\cite{hashemi2024shift} trains a surrogate model of the trajectory from the initial state, calibrates one quantile of the maximum normalized residual across the time horizon, and inflates the reachable set of the surrogate at each time step by that quantile.
The resulting flowpipe contains the trajectory with a probability that is marginal over the calibration trajectories, with one scalar setting every time step, whereas our constructions hold with confidence $1-\beta$ over the trajectory samples and select one level per time step.
We take their reported flowpipe as a supplied candidate and certify it with both constructions, without reproducing their training or calibration, on their two-dimensional benchmark
\begin{equation}
    \begin{aligned}
    \mathbf{x}_{k+1,1} &= 0.985\mathbf{x}_{k,2} + \sin(0.5\mathbf{x}_{k,1}) - 0.6\sin(\mathbf{x}_{k,1}+\mathbf{x}_{k,2}) - 0.07 + \mathbf{w}_{k,1},\\
    \mathbf{x}_{k+1,2} &= 0.985\mathbf{x}_{k,1} + \cos(0.5\mathbf{x}_{k,2}) - 0.6\cos(\mathbf{x}_{k,1}+\mathbf{x}_{k,2}) - 0.07 + \mathbf{w}_{k,2},
    \end{aligned}
\end{equation}
with $\mathbf{x}_0$ uniform on $[-0.5,0.5]^2$, $\mathbf{w}_k\sim\mathcal{N}(0,10^{-4}I)$, and $k=0,\ldots,50$, for which they report flowpipes at accuracy $0.95$ from a quantile-trained and from a mean-squared-error-trained surrogate.
We add Gaussian measurement noise with variance $0.0025$ to the recorded states, as their data generator provides, which matches the extent of their test trajectories at time step $k=0$.
The axis-aligned bounding box of their flowpipe at each time step, with center $c_k$ and half-extents $\rho_k\in\mathbb{R}^2$, is the supplied candidate through the sublevel set function
\begin{equation}
    g_k(x_k;c_k,\rho_k) = \left\|\mathrm{diag}(\rho_k)^{-1}(x_k-c_k)\right\|_\infty - 1,
\end{equation}
so that $\theta_k=0$ recovers their box and the modified set is their box scaled by $1+\theta^{*}_k$ about its center.
At their accuracy $1-\Delta=0.95$ with confidence $1-\beta=0.99$, that is, $\Delta=0.05$ for the scenario construction and $\Delta=0.02$ with $\epsilon=0.03$ for the DKW construction with equal allocation, \eqref{eq:scenarioSamples} requires $1,760$ trajectory samples and \eqref{eq:equalAllocSamples} requires $13,337,557$, and we evaluate their boxes and the certified tubes on 200,000 independent test trajectories.

Their quantile-trained box contains $0.961$ of the test trajectories over time steps 1 to 50, consistent with its accuracy of $0.95$, and $0.891$ over all time steps (Table~\ref{tab:ddreach}), since their set at time step 0 is the initial set itself, which the recorded state leaves under the measurement noise.
Both constructions certify the tube from either box and attain empirical accuracy $0.99$, taking $4$~ms and $34$~s to simulate the trajectory samples and $0.15$~ms and $3$~ms to select the levels, after $24$~s of evaluating the sublevel set functions on the DKW trajectory samples.
The certified tubes are respectively $21$ and $13$ percent larger than the quantile-trained box, whose bounds cut into the trajectories between time steps 15 and 40 in Figure~\ref{fig:ddreach}, and $29$ and $34$ percent smaller than the MSE trained box, which is $71$ percent larger than the quantile-trained box.
Each time step receives its own level, so the tubes tighten the quantile-trained box from time step 40 onward, where it exceeds the trajectories, and tighten the mean-squared-error-trained box at 47 and 50 of the 51 time steps.
The certified tubes from the two boxes differ by less than $1$ percent in volume, since the levels absorb the size of the supplied box and the certified volume is set by the trajectory samples and the shape of the box.

\section{Conclusion}\label{sec:conlc}

We present SAVER-Tubes, which compute stochastic reach tubes using sublevel set functions and the trajectory data from a system. 
For a fixed number of sampled trajectories, selecting the levels has computational cost linear in the time horizon.
We propose two approaches to generate stochastic reach tubes with different statistical guarantees, and establish the sample requirements each entails.
We employ our framework on benchmarks, including non-differentiable simulators, and improve the probability of reach tubes containing system trajectories provided from an existing approach. 

\section*{Acknowledgments}

Vignesh Sivaramakrishnan is supported by an appointment to the NRC Research Associateship Program at the Air Force Research Laboratory, Space Vehicles Directorate, administered by the Fellowships Office of the National Academies of Sciences, Engineering, and Medicine.
This material is based upon work supported by the National Science Foundation under NSF Grant Numbers CNS-1836900 and CPS-2551281, and by the Air Force Research Laboratory (AFRL) under agreement number FA9550-23-1-0646.  Any opinions, findings, and conclusions or recommendations expressed in this material are those of the authors and do not necessarily reflect the views of the National Science Foundation.

\section*{Declaration of generative AI and AI-assisted technologies in the\\ manuscript preparation process}
During the preparation of this work the authors used Anthropic's Claude Opus 5.5 in order to revise the TikZ source for Figures~\ref{fig:overview} and~\ref{fig:cartoon}, revise prose for clarity, and debug code for the numerical examples.
After using this tool/service, the authors reviewed and edited the content as needed and take full responsibility for the content of the published article.

\bibliographystyle{elsarticle-num}
\bibliography{refs}
\end{document}

%% file: figures/overview.tex
% Figure 1: what the scenario and DKW constructions do in this paper.
% In the manuscript preamble: \usepackage{tikz}
% Also in the preamble: \usetikzlibrary{arrows.meta}
% Include with: \includestandalone[width=\linewidth]{figures/overview}
\begin{tikzpicture}[>=Latex,line cap=round,line join=round,
  every node/.style={font=\Large}]
% All figure-specific definitions are local to this picture, so copying
% the complete tikzpicture also copies every required definition.

% Method colours, matching the example figures: scenario red, DKW green.
\definecolor{saverScenario}{HTML}{FF0000}
\definecolor{saverDKW}{HTML}{008000}
% A smooth periodic bump centred at angle #2, used to grow toes on a slice.
\def\bump#1#2{((0.5 + 0.5*cos((#1)-(#2)))^40)}
% One sublevel set function per time step: the boundary radius at angle #1,
% so that the shape changes along the horizon and the level scales it.
\def\shapeZero#1{(1 + 0.08*cos(2*(#1)) + 0.05*cos(3*(#1)+20))}
\def\shapeOne#1{(1 + 0.22*cos(2*((#1)-40)) + 0.25*\bump{#1}{60})}
\def\shapeK#1{(1 + 0.25*cos(2*((#1)-45)) + 0.60*\bump{#1}{35} + 0.40*\bump{#1}{80})}
\def\shapeT#1{(1 + 0.25*cos(2*((#1)-280)) + 0.55*\bump{#1}{280} + 0.35*\bump{#1}{240} + 0.25*\bump{#1}{320})}
% One time slice: centre (#1,#2), scale #3, shape macro #4, style #5.
\def\tubeslice#1#2#3#4#5{%
  \path[#5] plot[smooth,domain=0:360,samples=181,variable=\t]
    ({#1 + 0.72*(#3)*#4{\t}*cos(\t)},
     {#2 + 0.90*(#3)*#4{\t}*sin(\t)}) -- cycle;
}

% =====================================================================
% Panel (a): per-time sublevel sets assembled into a whole-trajectory tube.
% =====================================================================
\begin{scope}
  \draw[->,line width=0.8pt] (-1.0,-1.65) -- (7.4,-1.65) node[right] {$k$};
  \foreach \x/\lab in {0/0, 2.0/1, 4.0/k, 6.0/T}{
    \draw[line width=0.8pt] (\x,-1.73) -- (\x,-1.57);
    \node[below,inner sep=2pt] at (\x,-1.73) {$\lab$};
  }
  \node[below,inner sep=2pt] at (3.0,-1.73) {$\cdots$};
  \node[below,inner sep=2pt] at (5.0,-1.73) {$\cdots$};

  % Certified sets at every time step, scenario in red and DKW in green.
  % Each time step has its own sublevel set function, so the shape changes
  % along the horizon, and its own level, so the certified sets are much
  % larger than the initialized set at k and slightly smaller at 0 and T.
  % The larger of the two certified sets is drawn first at each time step.
  \tubeslice{0}{0}{0.46}{\shapeZero}{draw=saverDKW,fill=saverDKW!8,line width=1.2pt}
  \tubeslice{0}{0}{0.38}{\shapeZero}{draw=saverScenario,densely dashed,line width=1.2pt}
  \tubeslice{2.0}{0.35}{0.76}{\shapeOne}{draw=saverDKW,fill=saverDKW!8,line width=1.2pt}
  \tubeslice{2.0}{0.35}{0.64}{\shapeOne}{draw=saverScenario,densely dashed,line width=1.2pt}
  \tubeslice{4.0}{0.60}{0.92}{\shapeK}{draw=saverScenario,densely dashed,line width=1.2pt}
  \tubeslice{4.0}{0.60}{0.78}{\shapeK}{draw=saverDKW,fill=saverDKW!8,line width=1.2pt}
  \tubeslice{6.0}{0.40}{0.88}{\shapeT}{draw=saverScenario,densely dashed,line width=1.2pt}
  \tubeslice{6.0}{0.40}{0.78}{\shapeT}{draw=saverDKW,fill=saverDKW!8,line width=1.2pt}

  % Initialized sets: level zero of each sublevel set function.
  \tubeslice{0}{0}{0.55}{\shapeZero}{draw=black!85,dash dot,line width=1.3pt}
  \tubeslice{2.0}{0.35}{0.45}{\shapeOne}{draw=black!85,dash dot,line width=1.3pt}
  \tubeslice{4.0}{0.60}{0.36}{\shapeK}{draw=black!85,dash dot,line width=1.3pt}
  \tubeslice{6.0}{0.40}{1.00}{\shapeT}{draw=black!85,dash dot,line width=1.3pt}

  % Sampled trajectories, inside the scenario set at every time step and,
  % except for one at time step k, inside the DKW set.
  \draw[black!45,line width=0.6pt] plot[smooth] coordinates
    {(-0.8,0.10) (0.03,0.22) (2.28,0.95) (4.35,1.36) (5.90,1.08) (7.15,1.00)};
  \draw[black!45,line width=0.6pt] plot[smooth] coordinates
    {(-0.8,-0.10) (-0.16,-0.07) (1.86,-0.13) (3.60,0.01) (5.75,-0.44) (7.15,-0.50)};
  \draw[black!45,line width=0.6pt] plot[smooth] coordinates
    {(-0.8,0.20) (-0.12,0.27) (1.88,0.76) (4.93,1.41) (6.26,0.97) (7.15,0.80)};
  \draw[black!45,line width=0.6pt] plot[smooth] coordinates
    {(-0.8,-0.20) (0.06,-0.14) (2.17,0.17) (4.09,0.40) (6.38,0.00) (7.15,-0.20)};

  % The nominal trajectory: the initialized centres of the sublevel set
  % functions, which Algorithms 5 and 6 return.
  \draw[line width=1.2pt] plot[smooth] coordinates
    {(-0.8,-0.06) (0,0) (2.0,0.35) (4.0,0.60) (6.0,0.40) (7.30,0.36)};
  \foreach \cx/\cy in {0/0, 2.0/0.35, 4.0/0.60, 6.0/0.40}{
    \fill (\cx,\cy) circle (2.0pt);
  }
  \node[anchor=west,inner sep=2pt,font=\large] at (7.33,0.36) {$\hat c_k$};

  % An independent trajectory that reaches the scenario boundary at time
  % step k, placed with the same expression that draws that slice.
  \pgfmathsetmacro{\escX}{4.0 + 0.72*0.92*\shapeK{80}*cos(80)}
  \pgfmathsetmacro{\escY}{0.60 + 0.90*0.92*\shapeK{80}*sin(80)}
  \draw[black,densely dashed,line width=0.7pt] plot[smooth] coordinates
    {(-0.8,0.15) (-0.04,0.26) (2.08,0.95) (\escX,\escY) (5.61,0.68) (7.15,0.55)};
  \draw[line width=0.9pt] (\escX,\escY) circle (3.0pt);

  % Labels for the level choices at time step k.
  \node[anchor=west,inner sep=2pt,font=\large,saverScenario,fill=white]
    at (5.15,2.20) {$C_{\theta^{*}_{k}}$ (scenario)};
  \draw[saverScenario,thin] (5.13,2.10) -- (5.00,1.50);
  \node[anchor=north,inner sep=2pt,font=\large,saverDKW,fill=white]
    at (3.10,-0.72) {$C_{\theta^{*}_{k}}$ (DKW)};
  \draw[saverDKW,thin] (3.30,-0.70) -- (3.50,-0.04);

  % Initialized sets, labelled at k = 0.
  \node[anchor=west,inner sep=2pt,font=\large,black!85] at (-1.05,1.40)
    {initialized, $\theta_0=0$};
  \draw[->,thin,black!85] (-0.12,1.20) -- (-0.05,0.52);
  \node at (3.0,3.05)
    {$C_{\theta^{*}_{0}}\times\cdots\times C_{\theta^{*}_{k}}\times\cdots\times C_{\theta^{*}_{T}}$};

  % Per-time allocations for the DKW construction: the violation budget
  % Delta_k (grey) and the CDF error epsilon_k (green) differ across the
  % time horizon and sum to the whole-trajectory budgets.
  \draw[black!60,line width=0.6pt] (-0.6,-3.25) -- (6.6,-3.25);
  \foreach \x/\dh/\eh in {0/0.12/0.08, 2.0/0.28/0.12, 4.0/0.55/0.16, 6.0/0.22/0.10}{
    \fill[black!45] (\x-0.25,-3.25) rectangle (\x+0.25,-3.25+\dh);
    \fill[saverDKW!45] (\x-0.25,-3.25+\dh) rectangle (\x+0.25,-3.25+\dh+\eh);
  }
  \node[anchor=east,inner sep=2pt,font=\large,black!70] at (-0.75,-3.08) {$\Delta_k$};
  \node[anchor=east,inner sep=2pt,font=\large,saverDKW] at (-0.75,-2.66) {$\epsilon_k$};
  \node[anchor=west,inner sep=2pt,font=\large,black!70] at (6.55,-3.12)
    {$\textstyle\sum_k \Delta_k = \Delta$};
  \node[anchor=west,inner sep=2pt,font=\large,saverDKW] at (6.55,-2.62)
    {$\textstyle\sum_k \epsilon_k = \epsilon$};

  \node[font=\large] at (3.2,-3.80) {(a) per-time sets form the tube};
\end{scope}

% =====================================================================
% Panel (b): both level rules read off the same empirical CDF.
% =====================================================================
\begin{scope}[xshift=10.75cm,yshift=-1.65cm]
  \draw[->,line width=0.8pt] (-0.25,0) -- (4.95,0) node[right] {$\theta$};
  \draw[->,line width=0.8pt] (-0.25,0) -- (-0.25,4.6);
  \node[anchor=east,inner sep=3pt] at (-0.30,4.0) {$1$};
  \node[anchor=east,inner sep=3pt] at (-0.30,0) {$0$};

  % Confidence band: the empirical CDF shifted by the DKW error, clipped to
  % the unit interval. The true CDF lies in this band with confidence 1-beta_k.
  \begin{scope}
    \clip (-0.25,0) rectangle (4.95,4);
    \foreach \sh in {0.32,-0.32}{
      \draw[saverDKW!35,line width=0.8pt,yshift=\sh cm]
        (0,0) -- (0.44,0) -- (0.44,0.4) -- (0.77,0.4) -- (0.77,0.8) --
        (1.06,0.8) -- (1.06,1.2) -- (1.31,1.2) -- (1.31,1.6) --
        (1.62,1.6) -- (1.62,2.0) -- (1.93,2.0) -- (1.93,2.4) --
        (2.25,2.4) -- (2.25,2.8) -- (2.56,2.8) -- (2.56,3.2) --
        (3.06,3.2) -- (3.06,3.6) -- (3.81,3.6) -- (3.81,4.0) -- (4.6,4.0);
    }
  \end{scope}

  % True CDF, unknown, lying inside the band with confidence 1-beta_k.
  % It threads the centres of the empirical steps.
  \draw[saverDKW!75,densely dashed,line width=0.9pt] plot[smooth] coordinates
    {(0,0) (0.44,0.2) (0.77,0.6) (1.06,1.0) (1.31,1.4) (1.62,1.8)
     (1.93,2.2) (2.25,2.6) (2.56,3.0) (3.06,3.4) (3.81,3.8) (4.6,4.0)};

  % Empirical CDF of the sublevel set function evaluated on the N sampled
  % trajectories at time k.
  \draw[saverDKW,line width=1.2pt]
    (0,0) -- (0.44,0) -- (0.44,0.4) -- (0.77,0.4) -- (0.77,0.8) --
    (1.06,0.8) -- (1.06,1.2) -- (1.31,1.2) -- (1.31,1.6) --
    (1.62,1.6) -- (1.62,2.0) -- (1.93,2.0) -- (1.93,2.4) --
    (2.25,2.4) -- (2.25,2.8) -- (2.56,2.8) -- (2.56,3.2) --
    (3.06,3.2) -- (3.06,3.6) -- (3.81,3.6) -- (3.81,4.0) -- (4.6,4.0);

  % The sampled values themselves.
  \foreach \x in {0.44,0.77,1.06,1.31,1.62,1.93,2.25,2.56,3.06,3.81}{
    \draw[black!70,line width=0.8pt] (\x,-0.11) -- (\x,0.11);
  }

  % Initialized set: level zero on the same CDF, the starting point of both
  % constructions; its empirical probability is the fraction of sampled
  % trajectories the initialized set already contains.
  \draw[black,dash dot,line width=1.8pt] (1.19,0) -- (1.19,4.35);
  \draw[black!70,densely dotted,line width=0.8pt] (-0.25,1.2) -- (1.19,1.2);
  \fill[black] (1.19,1.2) circle (2.6pt);
  \draw[line width=1.2pt] (1.19,-0.17) -- (1.19,0.17);
  \node[below,inner sep=3pt] at (1.19,-0.17) {$0$};
  \node[anchor=north east,inner sep=3pt,black] at (1.03,-0.17) {initialized};

  % DKW: the empirical (1-Delta_k)-quantile, certified at 1-Delta_k-epsilon_k.
  \draw[saverDKW,densely dashed,line width=0.8pt] (-0.25,3.2) -- (2.56,3.2);
  \draw[saverDKW,densely dashed,line width=0.8pt] (2.56,0) -- (2.56,3.2);
  \fill[saverDKW] (2.56,3.2) circle (2.0pt);
  \node[anchor=east,inner sep=3pt] at (-0.30,3.2) {$1-\Delta_k$};
  \draw[black!55,line width=0.8pt] (-0.25,2.88) -- (2.56,2.88);
  \node[anchor=north east,inner sep=2pt,font=\large,black!55]
    at (-0.30,2.88) {$1-\Delta_k-\epsilon_k$};

  % Scenario: the smallest level containing every sampled value.
  \draw[saverScenario,densely dashed,line width=0.8pt] (3.81,0) -- (3.81,4.0);
  \fill[saverScenario] (3.81,4.0) circle (2.0pt);

  \node[rotate=90,anchor=south,inner sep=4pt,font=\large,saverDKW,fill=white]
    at (2.56,0.30) {DKW};
  \node[rotate=90,anchor=south,inner sep=4pt,font=\large,saverScenario,
    fill=white] at (3.81,0.30) {scenario};
  \node[anchor=west,inner sep=2pt,font=\large,fill=white] at (0.05,3.34)
    {$\pm\epsilon_k$};
  \node[font=\large] at (2.35,-2.15)
    {(b) level selection at time $k$};
\end{scope}

\end{tikzpicture}

%% file: figures/TikzNonConvex.tex
\begin{tikzpicture}[>=Latex,line cap=round,line join=round]

\def\saverRadius#1#2{%
  ((1 + 0.30*cos(3*(#1)+15) + 0.12*sin(2*(#1)-10))
    * (1+0.45*(#2)) * (1+0.05*(#2)*sin(2*(#1))))%
}
\def\topLevel{1.25}
% Mark one spatial point outside C_0 and inside C_{theta^*}.
% Use the same radius for the left point and both ends of its vertical lift.
\def\pointAngle{180}
\pgfmathsetmacro{\pointRadius}{0.5*(\saverRadius{\pointAngle}{0}+\saverRadius{\pointAngle}{\topLevel})}
% Project a horizontal slice into the right-hand panel.
\def\levelslice#1#2{%
  \path[#1] plot[smooth,domain=0:360,samples=181,variable=\t]
    ({\saverRadius{\t}{#2}*(cos(\t)+0.45*sin(\t))},
     {0.36*\saverRadius{\t}{#2}*sin(\t)+2*(#2)}) -- cycle;
}

\def\boundaryrib#1{%
  \draw[black!35,thin]
    plot[smooth,domain=-0.6:\topLevel,samples=41,variable=\s]
    ({\saverRadius{#1}{\s}*(cos(#1)+0.45*sin(#1))},
     {0.36*\saverRadius{#1}{\s}*sin(#1)+2*\s});
}
\begin{scope}[xshift=2.25cm,yshift=1.3cm]

  \path[draw=black!65,fill=black!3,dashed,line width=0.7pt]
    plot[smooth,domain=0:360,samples=181,variable=\t]
    ({\saverRadius{\t}{\topLevel}*cos(\t)},
     {\saverRadius{\t}{\topLevel}*sin(\t)}) -- cycle;
  \path[draw=black,fill=black!6,line width=0.7pt]
    plot[smooth,domain=0:360,samples=181,variable=\t]
    ({\saverRadius{\t}{0}*cos(\t)},{\saverRadius{\t}{0}*sin(\t)}) -- cycle;
  \draw[->] (-2.3,0) -- (2.3,0);
  \draw[->] (0,-2.3) -- (0,2.3);
  \fill (0,0) circle (2pt);
  \node (CzeroLabel) at (1.0,-1.2) {$C=C_0$};
  \draw[->,thin] (CzeroLabel.north) --
    ({\saverRadius{315}{0}*cos(315)},{\saverRadius{315}{0}*sin(315)});
  \node at (1.5,1.55) {$C_{\theta^*}$};
  \coordinate (xpoint) at
    ({\pointRadius*cos(\pointAngle)},
     {\pointRadius*sin(\pointAngle)});
  \fill (xpoint) circle (1.2pt);
  \node[above left=2pt] at (xpoint) {$x$};
\end{scope}
\begin{scope}[xshift=8cm]

  \foreach \a in {15,105}{\boundaryrib{\a}}
  \levelslice{draw=black!40,thin}{-0.6}
  \levelslice{draw=black!40,densely dashed,thin}{0.65}
  \levelslice{draw=black,fill=black!6,line width=0.7pt}{0}
  \draw[->] (-2.5,0) -- (2.5,0);
  \draw[->] (-1.2,-0.96) -- (1.2,0.96);

  \foreach \a in {225,270,330}{\boundaryrib{\a}}
  \levelslice{draw=black,line width=0.7pt}{0}
  \levelslice{draw=black,fill=black!9,line width=0.7pt}{\topLevel}
  \draw[->] (0,-1.8) -- (0,3.65) node[right] {$\theta$};
  \fill (0,0) circle (2pt);
  \node[anchor=east,inner sep=1pt] at (-1.45,-0.4) {$C=C_0$};
  \fill (0,{2*\topLevel}) circle (2pt);
  \node[right=3pt,fill=white,inner sep=1pt]
    at (0.04,{2*\topLevel}) {$(0,\theta^*)$};
  \coordinate (Pbot) at
    ({\pointRadius*(cos(\pointAngle)+0.45*sin(\pointAngle))},
     {0.36*\pointRadius*sin(\pointAngle)});
  \coordinate (Ptop) at
    ({\pointRadius*(cos(\pointAngle)+0.45*sin(\pointAngle))},
     {0.36*\pointRadius*sin(\pointAngle)+2*\topLevel});
  \draw[densely dotted,semithick] (Pbot) -- (Ptop);
  \fill (Pbot) circle (1.2pt);
  \fill (Ptop) circle (1.2pt);
  \node[above left=3pt,fill=white,inner sep=1pt] at (Pbot) {$(x,0)$};
  \node[above left=3pt] at (Ptop) {$(x,\theta^*)$};
  \node at (0,4.15) {$C_{\theta^*}=\{y:g(y)\leq\theta^*\}$};
\end{scope}
\end{tikzpicture}